\documentclass{article}

\usepackage{geometry}
\usepackage{graphicx}  % For figures
\usepackage{amsmath,amsfonts}  % Math packages
\usepackage{amssymb}
\usepackage{amsthm}
\allowdisplaybreaks
\usepackage{mathtools}
\usepackage{tikz}
\usepackage[tikz]{bclogo}
\usepackage{enumitem}
\usepackage{hyperref}

\usepackage[
    backend=biber,
    style=alphabetic,
    sorting=nyt,
    doi=true,
    url=true,
    isbn=false,
    maxbibnames=99,
    giveninits=true
]{biblatex}
\newcommand{\R}{\mathbb{R}}
\newcommand{\C}{\mathbb{C}}
\newcommand{\N}{\mathbb{N}}
\newcommand{\A}{\mathcal{A}}
\newcommand{\BB}{\mathcal{B}}
\newcommand{\CC}{\mathcal{C}}

\newcommand{\Hh}{\mathcal{H}}
\renewcommand{\Re}{\mathrm{Re}\,}
\renewcommand{\Im}{\mathrm{Im}\,}
\newcommand{\He}{\operatorname{He}}
\newcommand{\diag}{\operatorname{diag}}
\newcommand{\rank}{\operatorname{rank}}

\newcommand{\eps}{\varepsilon}

\newcommand{\Kcl}{\mathsf K}
\newcommand{\Z}{\mathsf Z}

\theoremstyle{plain}
\newtheorem{theorem}{Theorem}[section]
\newtheorem{proposition}[theorem]{Proposition}
\newtheorem{lemma}[theorem]{Lemma}
\newtheorem{corollary}[theorem]{Corollary}
\newtheorem{definition}[theorem]{Definition}
\newtheorem{assumption}[theorem]{Assumption}
\newtheorem{remark}[theorem]{Remark}

\numberwithin{equation}{section}

\title{Exponential stability of first-order boundary control systems with delayed feedback}

\author{
Ikram El Haskouki\thanks{ENSAM, Hassan II University of Casablanca, 150 Nile Boulevard, Casablanca 20670,
Morocco and University of Wuppertal, School of Mathematics and Natural Sciences, Gaußstraße 20, 42119 Wuppertal, Germany, \href{mailto:ikram.elhaskouki@gmail.com}{ikram.elhaskouki@gmail.com}.}
\and Bouchra Elghazi\thanks{University of Wuppertal, School of Mathematics and Natural Sciences, Gaußstraße 20, 42119 Wuppertal, Germany, \href{mailto:elghazi@uni-wuppertal.de}{elghazi@uni-wuppertal.de}.}
\and Hannes Gernandt\thanks{University of Wuppertal, School of Mathematics and Natural Sciences, Gaußstraße 20, 42119 Wuppertal and Fraunhofer IEG, Fraunhofer Research Institution for Energy Infrastructures and Geotechnologies IEG, 03046 Cottbus, Germany, \href{mailto:gernandt@uni-wuppertal.de}{gernandt@uni-wuppertal.de}.}
\and Birgit Jacob\thanks{University of Wuppertal, School of Mathematics and Natural Sciences, Gaußstraße 20, 42119 Wuppertal, Germany, \href{mailto:bjacob@uni-wuppertal.de}{bjacob@uni-wuppertal.de}.}
}

\date{}

\begin{document}

\maketitle

\begin{abstract}
This paper investigates the exponential stability of a class of first-order boundary control systems subject to boundary feedback involving multiple constant delays. By representing each delay through an auxiliary transport equation, we reformulate the closed-loop dynamics as a first-order system on an augmented state space and establish conditions for semigroup generation. For impedance-passive systems, we derive delay-independent sufficient conditions for contractivity and exponential stability in terms of linear matrix inequalities. Furthermore, by combining the multiplier method with a suitably constructed Lyapunov functional, we obtain explicit estimates of the exponential decay rate. For fixed delay values, we establish a necessary and sufficient frequency-domain criterion for exponential stability without requiring impedance passivity. Two examples involving the wave equation with delayed boundary feedback illustrate the delay-independent and delay-dependent stability criteria.
\end{abstract}

\section{Introduction}

Boundary feedback is a fundamental mechanism for the stabilization of distributed-parameter systems, as it allows energy dissipation through control actions applied at the boundary. However, time delays arising in sensing, communication, or actuation can significantly alter the closed-loop dynamics and compromise stability, even when the delays are arbitrarily small.
This sensitivity was first highlighted by Datko, Lagnese, and Polis \cite{DatkoLagnesePolis1986}, who demonstrated the destabilizing effects of delayed boundary feedback in wave equations. Datko \cite{Datko1988} subsequently showed that certain feedback-stabilized hyperbolic systems may lose stability under arbitrarily small delays.
\vspace{2mm}\\
These findings motivated extensive research on stability conditions for systems with delayed feedback. In particular, Nicaise and Pignotti \cite{NicaisePignotti2006} derived sufficient criteria for exponential stability of wave equations with delayed boundary or internal feedback using suitable observability inequalities, while also demonstrating that delays may have a destabilizing effect. Xu, Yung, and Li \cite{XuYungLi:2006} investigated wave systems with partially delayed boundary control and characterized the influence of instantaneous and delayed feedback weights on exponential stability. Subsequent developments addressed delayed feedback in wave networks \cite{NicaiseValein2007}, time-varying boundary delays \cite{NicaisePignottiValein2011}, and Timoshenko beam systems \cite{han2011exponential}. More recently, Zhou, Feng, and Wang \cite{Zhou2025} employed spectral analysis to derive necessary and sufficient conditions for exponential stability of a one-dimensional wave equation with delayed boundary feedback, while also examining its robustness to small delay perturbations.
\vspace{2mm}\\
Among the analytical approaches used to study the stabilization of hyperbolic systems, multiplier methods have proved particularly effective in establishing energy inequalities and deriving quantitative decay estimates. The foundations of this 
methodology can be found in the contributions of Lions \cite{Lions1988}, Komornik and Zuazua \cite{KomornikZuazua1990}, and Komornik \cite{Komornik1994}. 
Of particular relevance to the stabilization of wave equations with spatially varying coefficients is the work of Cox and Zuazua \cite{CoxZuazua1995}, who investigated quantitative energy decay for a nonhomogeneous string subject to boundary damping. A broader perspective on the observation and control of infinite-dimensional systems is provided by Tucsnak and Weiss \cite{TucsnakWeiss2009}.
\vspace{2mm}\\
While several studies on delayed boundary stabilization have largely focused on specific hyperbolic equations \cite{DatkoLagnesePolis1986,NicaisePignotti2006,XuYungLi:2006,han2011exponential}, port-Hamiltonian (pH) systems provide a unified, structure-preserving framework for the modeling and analysis of a broad class of distributed-parameter systems, encompassing one-dimensional transport equations, wave equations, and Timoshenko beam models \cite{GorZwaMas:2005,Villegas2007,JacobZwart2012,AugJac:14}. By making the underlying energy, interconnection, and dissipation structures explicit, this framework offers a systematic approach to the study of well-posedness, passivity, and stability \cite{Schaft:06,SchMas:02,SchJelt:14}. 
In this setting, multiplier techniques have also proved effective in deriving quantitative stability estimates. In particular, Mora and Morris \cite{MoraMorris2022} established explicit exponential decay bounds for pH systems with one-sided boundary damping. They subsequently extended their approach to spatially varying first-order pH systems, employing general scalar multiplier functions to obtain explicit estimates of the exponential decay rate \cite{MoraMorris2024}.
\vspace{2mm}\\
In the presence of delayed boundary feedback, the derivation of explicit decay estimates requires accounting for both the energy of the plant and the contribution of the boundary output history. While delay-independent conditions are particularly appealing from a robustness perspective, they may be conservative when the delay values are known. Indeed, exponential stability may persist for particular delay values even when the underlying dissipation condition fails. This naturally raises the question of whether exponential stability can be characterized for prescribed delays under more general assumptions.
\vspace{2mm}\\
A complementary approach is provided by frequency-domain methods, which allow exponential stability to be characterized through spectral and resolvent properties of the underlying generator. For port-Hamiltonian systems generating contraction semigroups, Trostorff and Waurick \cite{TW26} established a characterization of exponential stability in terms of the uniform invertibility of a family of boundary matrices along the imaginary axis. Their analysis relies on the contractivity of the associated semigroup, which guarantees that the open right half-plane lies in the resolvent set of the generator. 
\vspace{2mm}\\
Motivated by these developments, we investigate the exponential stability of first-order boundary control systems subject to boundary feedback involving multiple constant delays. Our analysis combines energy-based and frequency-domain approaches within a unified semigroup framework.
\vspace{2mm}\\
The main contributions of this paper are as follows.
\begin{enumerate}[label=(\roman*),leftmargin=2.2em]
\item We construct an augmented first-order realization of boundary control systems with multiple delayed feedback terms and establish conditions for semigroup generation.

\item For impedance-passive plants, we derive a delay-independent linear matrix inequality ensuring contractivity of the closed-loop semigroup (Proposition~\ref{prop:generation}). Under an additional endpoint estimate and the strict form of this inequality, we combine the multiplier method with a suitably constructed Lyapunov functional to establish exponential stability for every positive delay vector and obtain explicit decay rate estimates in terms of the system parameters, feedback gains, and delay values (Theorem~\ref{thm:explicit-decay}).

\item For fixed delays, we establish a necessary and sufficient frequency-domain criterion for exponential stability in terms of an explicit characteristic matrix, without requiring impedance passivity or boundedness of the closed-loop semigroup (Theorem \ref{thm:frequency-test}).
\end{enumerate}
The remainder of this paper is organized as follows. Section $2$ introduces the first-order boundary control system, its delay-augmented formulation, and the associated semigroup generation results. Section $3$ establishes delay-independent sufficient conditions for exponential stability and derives explicit decay estimates. Section $4$ provides a necessary and sufficient frequency-domain criterion for exponential stability for fixed delays. Finally, Section $5$ illustrates the theoretical results through the wave equation and examines the sensitivity of exponential stability to delay perturbations.

\subsection*{Notation}
Throughout this paper, $x(\zeta,t)$ denotes the state of the system, where $\zeta$ is the spatial variable and $t$ is the time variable. We use $\dot{x}$ to denote the derivative of $x$ 
with respect to time, while $x'$ denotes its derivative with respect to the spatial variable $\zeta$. For a 
square matrix $K$, its Hermitian part is defined by $ \operatorname{He}(K) := \frac{K+K^*}{2},$
where $K^*$ denotes the conjugate transpose of $K$.
For a Hermitian matrix $P\in\mathbb{C}^{n\times n}$, we denote by
$\lambda_{\min}(P)$ and $\lambda_{\max}(P)$ its smallest and largest
eigenvalues, respectively. For a matrix $A\in\mathbb{C}^{m\times n}$,
we denote by $\sigma_{\min}(A)$ its smallest singular value. We denote by $\mathrm H^1((0,1);\mathbb C^n)$ the Sobolev space of functions $f\in\mathrm L^2((0,1);\mathbb C^n)$ whose weak derivative $f'$ belongs to
$\mathrm L^2((0,1);\mathbb C^n)$, equipped with the norm
\[
    \|f\|_{\mathrm H^1}^2
    :=\|f\|_{\mathrm L^2}^2+\|f'\|_{\mathrm L^2}^2.
\]
By the continuous embedding $\mathrm{H}^1((0,1);\mathbb{C}^n)\hookrightarrow C([0,1];\mathbb{C}^n)$, the endpoint values $q(0)$ and $q(1)$ are well defined for every $q\in \mathrm{H}^1((0,1);\mathbb{C}^n)$.

\section{The boundary control system and its delay augmentation}\label{sec:setting}

We consider the first-order boundary control system \cite{GorZwaMas:2005,JacobZwart2012} of the form
\begin{equation}
\label{eq:phs_og}
\begin{aligned}
    \frac{\partial x}{\partial t}(\zeta,t) &= \left(P_1 \frac{\partial}{\partial \zeta} + P_0(\zeta) \right) \mathcal{H}(\zeta) x(\zeta,t), \quad t >0, \quad \zeta \in (0,1) \\
     u(t) &= W_{B,1} \begin{pmatrix}
         (\Hh x)(1,t) \\
         (\Hh x)(0,t)
     \end{pmatrix}, \quad  
     0 = W_{B,2} \begin{pmatrix}
         (\Hh x)(1,t) \\
         (\Hh x)(0,t)
     \end{pmatrix}, \\
    y(t) &= W_{C}\begin{pmatrix}
         (\Hh x)(1,t) \\
         (\Hh x)(0,t)
     \end{pmatrix},  \quad 
    x(\zeta,0) = x_0(\zeta), \quad \zeta \in (0,1) .
\end{aligned}
\end{equation}
Here, $t\ge 0$ denotes the time, $x(\cdot,t)\in \mathrm L^2((0,1);\C^n)$ is the state, $u(t)\in \C^m$ the input, $y(t)\in \C^m$ the output at time $t$. 
For simplicity, we restrict our attention to the interval $[0,1]$. Similar results hold for an arbitrary compact interval.

As the state space, we choose $X:= \mathrm L^2((0,1);\C^n)$ equipped with the inner product
$$ \langle x,\widetilde x\rangle_X
  :=\int_0^1 \widetilde x(\zeta)^*\Hh(\zeta)x(\zeta)\,\mathrm{d}\zeta.
$$
Further, we define $\A: D(\A) \to X$ and $\BB, \CC: D(\A) \to \C^{m}$ by
\begin{align}
  \A x
  &:=P_1(\Hh x)' + P_0 \Hh x,
  \label{eq:plant-operator}\\
  D(\A)
  &:=\left\{x\in X:\ \Hh x\in \mathrm H^1((0,1);\C^n),\quad
       W_{B,2}\begin{pmatrix}
           (\Hh x)(1)\\ (\Hh x)(0)
       \end{pmatrix}=0\right\},
  \label{eq:plant-domain}\\
  \BB x&:=W_{B,1}\begin{pmatrix}
           (\Hh x)(1)\\ (\Hh x)(0)
       \end{pmatrix},
  \qquad
  \CC x:=W_C\begin{pmatrix}
           (\Hh x)(1)\\ (\Hh x)(0)
       \end{pmatrix}.
  \label{eq:boundary-operators}
\end{align}
Thus, the first-order boundary control system \eqref{eq:phs_og} can be equivalently written as 
\begin{equation}\label{eqn:pHS}
\begin{aligned}
    \dot x(t) &= \A x(t), \qquad t \ge0, \qquad x(0)=x_{0}, \\
    u(t) &= \BB x(t), \\
    y(t) &= \CC x(t) .
\end{aligned}
\end{equation}
Let $r\in\N$, $\tau_j>0$, $K_0,K_j\in\C^{m\times m}$, $j=1,\ldots,r.$ 
Set $\tau_{\max}:=\displaystyle\max_{1\leq j\leq r}\tau_j$ and let 
$g\in \mathrm L^2((-\tau_{\max},0);\mathbb{C}^m)$ denote the history of the boundary output. We define 
the extended output by
\begin{equation}\label{def:y_tilde}
    \tilde{y}(s):=
    \begin{cases}
        g(s), & s\in[-\tau_{\max},0),\\
        \CC x(s), & s\geq 0.
    \end{cases}
\end{equation}
We consider the delayed boundary feedback 
\begin{equation}
  \BB x(t)+K_0\CC x(t)+\sum_{j=1}^r K_j \tilde{y}(t-\tau_j)=0.
  \label{eq:delayed-feedback}
\end{equation}
We impose the following standing assumptions on the system operators \eqref{eq:phs_og}. 
\begin{assumption}
\label{ass:plant}
The coefficients and boundary matrices satisfy:
\begin{enumerate}[label=(\alph*),leftmargin=2.2em]
\item $P_1=P_1^*\in\C^{n\times n}$ is invertible and $P_0\in \mathrm L^\infty((0,1);\C^{n\times n})$;
\item $\Hh\in \mathrm W^{1,\infty}((0,1);\C^{n\times n})$, $\Hh(\zeta)=\Hh(\zeta)^*$, and there are constants $0<h_-\le h_+$ such that
\[
  h_-I_n\le \Hh(\zeta)\le h_+I_n
  \quad\text{for almost every }\zeta\in(0,1);
\]
\item $W_{B,1},W_C\in\C^{m\times 2n}$, $W_{B,2}\in\C^{(n-m)\times 2n}$, where $1\le m\le n$.
\end{enumerate}
\end{assumption}
\begin{definition}
The boundary control system \eqref{eq:phs_og} is said to be a
\emph{port-Hamiltonian (pH) system} if Assumption \ref{ass:plant} holds and the system is impedance passive, i.e.,
\begin{equation}
  \Re\langle \A x,x\rangle_X
  \le \Re\langle \BB x,\CC x\rangle_{\C^m},
  \qquad x\in D(\A).
  \label{eq:plant-passivity}
\end{equation}
\end{definition}
Impedance passivity implies that $\He(P_{0}(\zeta)) \le 0$ 
for almost every~$\zeta \in (0,1).$ Moreover, the restriction
\[
  A_0:=\A\big|_{D(\A)\cap\ker\BB}
\]
generates a contraction semigroup on $X.$ The corresponding boundary control and observation system $(\A,\BB,\CC)$ is impedance passive, well-posed, and regular; see \cite{Villegas2007,JacobZwart2012,AugJac:14}.

\subsection{Augmented state-space formulation and semigroup generation}
In the following, we introduce an augmented system where the delay terms in the boundary feedback \eqref{eq:delayed-feedback} are incorporated in the state variables. For each delay $\tau_j>0$, we introduce the transport state
\begin{equation*}
  z_j(\zeta,t):= \tilde y(t-\zeta\tau_j),  \qquad \zeta \in[0,1],
\end{equation*}
which formally satisfies
\begin{equation*}
  \partial_t z_j(\zeta,t)=-\tau_j^{-1}\partial_\zeta z_j(\zeta,t),
  \qquad z_j(0,t)=\CC x(t)
\end{equation*}
and for given initial values $g\in \mathrm L^2((-\tau_{\max},0);\C^m)$ of the output history, we will initialize $z_j(\zeta,0)=g(-\zeta \tau_j)$. Fix $\tau:=(\tau_1,\ldots,\tau_r)$ and set 
\[
  X_{\tau} := X \times \prod_{j=1}^r \mathrm L^2((0,1);\C^m).
\]
For Hermitian matrices $Q_j=Q_j^*>0$, we equip $X_{\tau}$ with the equivalent inner product
\begin{equation}
\begin{aligned}
  \langle
   Z,\tilde Z
  \rangle_{X_{\tau}}
  :=\langle x,\widetilde x\rangle_X
  +\sum_{j=1}^r\tau_j\int_0^1
     \widetilde z_j(\zeta)^*Q_jz_j(\zeta)\,d\zeta,
\end{aligned}
\label{eq:augmented-inner-product}
\end{equation}
where $Z=(x,z_1,\ldots,z_r).$ Define
\begin{equation}
  \A_{\tau}Z
  :=
  (\A x,-\tau_1^{-1}z_1',\ldots,-\tau_r^{-1}z_r'),
  \label{eq:augmented-generator}
\end{equation}
with domain
\begin{align*}
D(\A_{\tau}):=\Bigl\{(x,z_1,\ldots,z_r):\;&x\in D(\A),\,
z_j\in \mathrm H^1((0,1);\C^m),\, z_j(0)=\CC x,\, j=1,\ldots,r,\\ 
&\BB x+K_0\CC x+\sum_{j=1}^rK_jz_j(1)=0\Bigr\}.
\end{align*}
Thus, the first-order boundary control system with delayed boundary feedback leads to the following abstract Cauchy problem
\begin{equation}\label{eq:closedloop_system}
\begin{aligned}
    \dot Z(t) &= \A_{\tau} Z(t) ,\quad  Z(0) = \begin{pmatrix}
        x_{0} & g(-\cdot \tau_{1}) & \ldots & g(-\cdot \tau_{r})
    \end{pmatrix} .
\end{aligned}
\end{equation}
For the general generation criterion for $\mathcal{A}_{\tau}$ we use the notation of \cite[Theorem~1.5]{jacob2015c}. We partition the for boundary matrix as follows
\begin{equation} \mathsf W_{K_0} :=\begin{bmatrix}W_{B,1}+K_0W_C\\W_{B,2}\end{bmatrix} =[\,\mathsf W_1\quad\mathsf W_0\,], \qquad \mathsf W_1,\mathsf W_0\in\C^{n\times n}. \label{eq:instantaneous-boundary-matrix} \end{equation} 
By Assumption~\ref{ass:plant}, the eigenvalues of $P_1\Hh(\zeta)$ are real and nonzero, since $P_1\Hh$ is similar to the Hermitian invertible matrix $\Hh^{1/2}P_1\Hh^{1/2}$. Their numbers $n_+$ and $n_-$ are constant, and $n_++n_-=n$. Let $Z^+(\zeta)$ and $Z^-(\zeta)$ be the spans of the eigenvectors  corresponding to its positive and negative eigenvalues, respectively.

\medskip
To characterize when $\mathcal{A}_{\tau}$ generates a $C_0$-semigroup, we use the additional diagonalization assumption from \cite[Theorem~1.5]{jacob2015c}:
\begin{equation}
P_1\Hh(\zeta) =S(\zeta)^{-1} \begin{bmatrix}\Lambda(\zeta)&0\\0&\Theta(\zeta)
\end{bmatrix} S(\zeta), \qquad S,\Lambda,\Theta\in C^1([0,1];\C^{n}), 
\label{eq:jmz-diagonalisation} 
\end{equation} 
where $S(\zeta)$ is invertible, and $\Lambda$ and $\Theta$ are real diagonal matrices with strictly positive and strictly negative diagonal entries, respectively.
Furthermore, we define the Hermitian matrix $\mathcal M_{Q} \in \C^{(r+1)m \times (r+1)m}$ by
\begin{equation}
  \mathcal M_Q
  :=\frac12
  \begin{bmatrix}
    2\He(K_0)-\displaystyle\sum_{j=1}^rQ_j & K_1 & \cdots & K_r\\
    K_1^* & Q_1 & & 0\\
    \vdots & & \ddots & \\
    K_r^* & 0 & & Q_r
  \end{bmatrix}.
  \label{eq:multi-delay-LMI}
\end{equation}

\begin{proposition}\label{prop:generation} 
Let Assumption~\ref{ass:plant} hold and let $\tau_j>0$ for $j=1,\ldots,r$. For arbitrary $Q_j=Q_j^*>0$, the augmented operator has the first-order representation 
\[ \A_{\tau}Z= \left(\widetilde P_1\frac{\rm d}{{\rm d}\zeta}+\widetilde P_0\right) \widetilde\Hh_Q Z, 
\] where 
\begin{equation} 
\begin{aligned} 
\widetilde P_1&=\diag(P_1,-\tau_1^{-2}Q_1^{-1},\ldots, -\tau_r^{-2}Q_r^{-1}),\quad  \widetilde P_0=\diag(P_0,0_m,\ldots,0_m),\\ \widetilde\Hh_Q&=\diag(\Hh,\tau_1Q_1,\ldots,\tau_rQ_r) \end{aligned}. 
\label{eq:augmented-pH-matrices}
\end{equation}
Then the augmented system fulfills Assumption~\ref{ass:plant} and the following assertions hold. 

\begin{enumerate}[label=\textup{(\roman*)},leftmargin=2.2em] \item If additionally \eqref{eq:jmz-diagonalisation} holds then the following conditions are equivalent: 

\begin{enumerate}[label=\textup{(\alph*)},leftmargin=2.2em] \item $\A_{\tau}$ generates a $C_0$-semigroup on $X_{\tau}$; 

\item  $\mathsf W_1\Hh(1)Z^+(1) \oplus\mathsf W_0\Hh(0)Z^-(0)=\C^n$; 

\item the closed-loop operator $A_{K_0}:=\A\big|_{\{x\in D(\A):\,\BB x+K_0\CC x=0\}}$ generates a $C_0$-semigroup on $X$. 
\end{enumerate} 

\item If \eqref{eq:jmz-diagonalisation} holds, the plant \eqref{eqn:pHS} is port-Hamiltonian and $\He(K_0)\geq0$, then the conditions in \textup{(i)} hold. 

\item If the system is port-Hamiltonian, i.e.\ \eqref{eq:plant-passivity} holds, and $\mathcal M_Q\geq0$ for some $Q_j=Q_j^*>0$, then $\A_{\tau}$ generates a contraction semigroup with respect to the inner product \eqref{eq:augmented-inner-product}.

\item If $\A_{\tau}$ generates a $C_0$-semigroup, then it has compact resolvent. 

\end{enumerate} 
\end{proposition}

\begin{proof}
We first prove the first-order representation with the matrices and operators given by  \eqref{eq:augmented-pH-matrices}.
The representation follows from the definition of $\A_{\tau}$ and the identities 
\[ -\tau_j^{-2}Q_j^{-1}(\tau_jQ_jz_j)'=-\tau_j^{-1}z_j', \qquad j=1,\ldots,r. \] Moreover, the energy inner product induced by $\widetilde\Hh_Q$ is precisely \eqref{eq:augmented-inner-product}. 
\begin{itemize}
\item[\rm (i)] Since we have a first-order boundary control system of the form \eqref{eq:phs_og}, we can use the generation result  \cite[Theorem~1.5]{jacob2015c}. Note that therein $P_0$ is a matrix, whereas here $P_0\in{\rm L}^\infty((0,1),\mathbb{C}^{n\times n})$. However, this is a bounded perturbation of $\mathcal{A}_{\tau}$ which does not change the property of $\mathcal{A}_{\tau}$ being a semigroup generator. First, we show (a) $\Leftrightarrow$ (b). By \eqref{eq:augmented-pH-matrices},  
\[ \widetilde P_1\widetilde{\Hh}_Q = \diag\left( P_1\Hh,-\tau_1^{-1}I_m,\ldots,-\tau_r^{-1}I_m \right), \] 
the positive and negative spectral subspaces of $\widetilde P_1\widetilde{\Hh}_Q$ are given by
\[ 
\widetilde Z^+(\zeta) =Z^+(\zeta)\times\{0\}^{rm}, \qquad \widetilde Z^-(\zeta) =Z^-(\zeta)\times\C^{rm}.
\] 

In particular, the augmented system inherits the continuously differentiable diagonalization \eqref{eq:jmz-diagonalisation} from the plant. Let $\widetilde W_B= [\widetilde W_1\ \widetilde W_0]$ denote the boundary matrix of the augmented system, that is, its boundary conditions are given by 
\[ 
\widetilde W_B \begin{pmatrix} (\widetilde{\Hh}_Q Z)(1)\\ (\widetilde{\Hh}_Q Z)(0) \end{pmatrix}=0. 
\] 
According to \cite[Theorem~1.5]{jacob2015c}, the generation condition for the augmented system is 
\[ 
\widetilde W_1\widetilde{\Hh}_Q(1) \widetilde Z^+(1) \oplus \widetilde W_0\widetilde{\Hh}_Q(0) \widetilde Z^-(0) =\C^{n+rm}. 
\] 

To verify this condition, let $\xi_+\in Z^+(1)$, $\xi_-\in Z^-(0)$ and $d_j\in\C^m$, $j=1,\ldots,r$, and set
\[ 
Z_1= \begin{pmatrix} \xi_+\\0\\\vdots\\0 \end{pmatrix} \in\widetilde Z^+(1), \qquad Z_0= \begin{pmatrix} \xi_-\\d_1\\\vdots\\d_r \end{pmatrix} \in\widetilde Z^-(0). 
\] 
Writing 
$v= \begin{pmatrix} \Hh(1)\xi_+\\ \Hh(0)\xi_- \end{pmatrix}$, the definition of the augmented boundary conditions yields 
\begin{equation} 
\widetilde W_1\widetilde{\Hh}_Q(1)Z_1 +\widetilde W_0\widetilde{\Hh}_Q(0)Z_0 = \begin{pmatrix} \mathsf W_{K_0}v\\ d_1-W_Cv\\ \vdots\\ d_r-W_Cv \end{pmatrix}. \label{eq:augmented-incoming-matrix} \end{equation} 
Note that the delayed feedback matrices $K_j$, $j=1,\ldots,r$, do not appear on the right-hand side, since the augmented delay components of $Z_1$ are zero. For any given $b\in\C^n$ and $c_j\in\C^m$, $j=1,\ldots,r$, the equation 
\[ 
\begin{pmatrix} \mathsf W_{K_0}v& d_1-W_Cv& \ldots& d_r-W_Cv \end{pmatrix} = \begin{pmatrix} b&c_1&\ldots&c_r \end{pmatrix} 
\]
is solvable if and only if there exist $\xi_+\in Z^+(1)$ and $\xi_-\in Z^-(0)$ such that 
\[ 
\mathsf W_{K_0} \begin{pmatrix} \Hh(1)\xi_+\\ \Hh(0)\xi_- \end{pmatrix} =b.
\] 
Indeed, once such $\xi_+$ and $\xi_-$ have been determined, the remaining equations are satisfied by choosing $d_j=c_j+W_Cv$. Since $\dim Z^+(1)+\dim Z^-(0)=n$, the generation condition for the augmented system is therefore equivalent to \[ \mathsf W_1\Hh(1)Z^+(1) \oplus \mathsf W_0\Hh(0)Z^-(0) =\C^n, \] which is precisely condition~(b) in~(i). This proves the equivalence of~(a) and~(b). 
Next, we show (b) $\Leftrightarrow$ (c). Since the domain of $A_{K_0}$ is given by the boundary matrix $\mathsf W_{K_0}=[\,\mathsf W_1\quad\mathsf W_0\,]$ this follows from \cite[Theorem~1.5]{jacob2015c}.  

\item[\rm (ii)]
Let $\xi_+\in Z^+(1)$ and $\xi_-\in Z^-(0)$ be such that 
\[ 
\mathsf W_1\Hh(1)\xi_+ +\mathsf W_0\Hh(0)\xi_-=0. 
\] 
Setting  $v= \begin{pmatrix} \Hh(1)\xi_+\\ \Hh(0)\xi_- \end{pmatrix}$,  we have $\mathsf W_{K_0}v=0$, that is,
\[ 
W_{B,2}v=0, \qquad W_{B,1}v=-K_0W_Cv. 
\] 
Hence, by impedance passivity and $\He(K_0)\geq0$, 
\[ 
\frac12 v^*\diag(P_1,-P_1)v \leq \Re\big((W_Cv)^*W_{B,1}v\big) =-(W_Cv)^*\He(K_0)W_Cv \leq0.
\] 

On the other hand, since $P_1\Hh(\zeta)$ is self-adjoint with respect to the inner product induced by $\Hh(\zeta)$, we have 
\[
\xi_+^*\Hh(1)P_1\Hh(1)\xi_+>0 \qquad\text{if }\xi_+\neq0, 
\] 
and 
\[ 
\xi_-^*\Hh(0)P_1\Hh(0)\xi_-<0 \qquad\text{if }\xi_-\neq0. 
\] 
Consequently, 
\[ 
v^*\diag(P_1,-P_1)v = \xi_+^*\Hh(1)P_1\Hh(1)\xi_+ -\xi_-^*\Hh(0)P_1\Hh(0)\xi_- 
\] 
is strictly positive whenever $(\xi_+,\xi_-)\neq(0,0)$. Thus $\xi_+=\xi_-=0$. Since $\dim Z^+(1)+\dim Z^-(0)=n$, it follows that 
\[ 
\mathsf W_1\Hh(1)Z^+(1) \oplus \mathsf W_0\Hh(0)Z^-(0) =\C^n. 
\] 
Hence, the assertion now follows from~\textup{(i)}.

\item[\rm (iii)] For $Z\in D(\A_{\tau})$, set $y=\CC x$, $y_j=z_j(1)$ and $\eta=(y^\top,y_1^\top,\ldots,y_r^\top)^\top$. Impedance passivity, integration by parts in the transport components and the boundary conditions give \begin{align} \Re\langle\A_{\tau}Z,Z\rangle_{X_{\tau}} &\leq\Re\langle\BB x,y\rangle +\tfrac12\sum_{j=1}^r(y^*Q_jy-y_j^*Q_jy_j)=-\eta^*\mathcal M_Q\eta\leq0. \label{eq:augmented-dissipation} \end{align}
Now \cite[Theorem~1.1]{jacob2015c} for $P_0=0$ implies that $\A_{\tau}-\widetilde{P}_0\widetilde{\mathcal{H}}_Q$ generates a contraction semigroup on the energy space $X_{\tau}$. Adding the bounded operator $\widetilde{P}_0\widetilde{\mathcal{H}}_Q$ which is dissipative in $X_{\tau}$ preserves this property.

\item[\rm (iv)]
The identities 
\[ 
(\Hh x)'=P_1^{-1}(\A x-P_0\Hh x),\qquad z_j'=-\tau_j(\A_{\tau}Z)_j, 
\] 
where $(\A_{\tau}Z)_j$ denotes the $j$th transport component, show that the graph norm of $\A_{\tau}$ dominates  
$\|\Hh x\|_{\mathrm H^1}+\sum_{j=1}^r\|z_j\|_{\mathrm H^1}$. 
Since multiplication by $\Hh^{-1}$ is bounded on $\mathrm L^2((0,1);\mathbb C^n)$, the compact embedding of $\mathrm H^1$ into $\mathrm L^2((0,1);\mathbb C^m)$ implies that $D(\A_{\tau})$, equipped with the graph norm, is compactly embedded in $X_{\tau}$. If $\A_{\tau}$ generates a $C_0$-semigroup, its resolvent set is nonempty. The resolvent is bounded into the graph norm and is therefore compact.
\end{itemize}
\end{proof}

\subsection{Classical solutions of the original and augmented system}

We establish the correspondence between solutions of the first-order boundary control system with delayed boundary feedback \eqref{eqn:pHS} and  \eqref{eq:delayed-feedback} and the abstract Cauchy problem on the augmented state space \eqref{eq:closedloop_system}.

\begin{definition} 
Let $x_0\in D(\A)$ and $g\in \mathrm H^1((-\tau_{\max},0);\C^m)$ satisfy the compatibility conditions \begin{equation}\label{eq:compatibility} g(0)=\CC x_0,\qquad \BB x_0+K_0\CC x_0 +\sum_{j=1}^r K_jg(-\tau_j)=0. 
\end{equation} 

A function $x\in C^1([0,\infty);X)$ is called a \emph{classical solution} of \eqref{eqn:pHS} with delayed boundary feedback \eqref{eq:delayed-feedback} if $x(t)\in D(\A)$ for every $t\geq0$ and 
\[ 
\dot x(t)=\A x(t),\qquad x(0)=x_0, 
\] together with 
\[ 
\BB x(t)+K_0\CC x(t) +\sum_{j=1}^r K_j\tilde y(t-\tau_j)=0, \qquad t\geq0,
\] 
where $\tilde y$ is defined as in \eqref{def:y_tilde}. A function $Z\in C^1([0,\infty);X_{\tau})$ is called a \emph{classical solution} of \eqref{eq:closedloop_system} if $Z(t)\in D(\A_{\tau})$ for every $t\geq0$ and
\[ 
\dot Z(t)=\A_{\tau}Z(t),\qquad Z(0)=Z_0. 
\]
A function $Z\in C([0,\infty);X_{\tau})$ is called a \emph{mild solution} of \eqref{eq:closedloop_system} if 
$\int_0^t Z(s)\,\mathrm ds\in D(\A_{\tau})$ 
and
\[ 
Z(t)=Z_0+ \A_{\tau}\int_0^t Z(s)\,\mathrm ds, \qquad t\geq0. 
\] 
\end{definition} 

We have the following relation between the classical solutions of \eqref{eqn:pHS}--\eqref{eq:delayed-feedback} and \eqref{eq:closedloop_system}.

\begin{theorem}\label{batkai}

Suppose that $\A_{\tau}$ generates a $C_0$-semigroup $(T_{\tau}(t))_{t\geq0}$ on $X_{\tau}$. Let $x_0\in D(\A)$ and $g\in\mathrm H^1((-\tau_{\max},0);\C^m)$ satisfy \eqref{eq:compatibility} and define 
\[ 
Z_0= \begin{pmatrix} x_0 & g(-\tau_1\,\cdot)& \ldots& g(-\tau_r\,\cdot) \end{pmatrix}. 
\] 
Then the following assertions hold. \begin{enumerate}[label=\textup{(\roman*)}] \item Every classical solution $x$ of \eqref{eqn:pHS} with delayed boundary feedback \eqref{eq:delayed-feedback} induces a classical solution $Z=(x,z_1,\ldots,z_r)$ of \eqref{eq:closedloop_system} with initial state $Z_0$, where \begin{equation}\label{eq:solution-correspondence} 
z_j(\zeta,t)=\tilde y(t-\tau_j\zeta), \qquad j=1,\ldots,r. 
\end{equation} 

\item Conversely, the first component of every classical solution $Z$ of \eqref{eq:closedloop_system} with initial state $Z_0$ is a classical solution of \eqref{eqn:pHS} with delayed boundary feedback \eqref{eq:delayed-feedback}, and its transport components satisfy \eqref{eq:solution-correspondence}. \item The system \eqref{eqn:pHS} with delayed boundary feedback \eqref{eq:delayed-feedback} admits a unique classical solution for the initial state $x_0$ and history $g$. 
\end{enumerate} \end{theorem} 
\begin{proof}
First note that the compatibility conditions \eqref{eq:compatibility} imply $Z_0\in D(\A_{\tau})$. 
\begin{itemize}
    \item[\rm (i)]
Let $x$ be a classical solution of \eqref{eqn:pHS} with delayed boundary feedback \eqref{eq:delayed-feedback}. Since
\[ 
(\Hh x(t))' =P_1^{-1}\bigl(\dot x(t)-P_0\Hh x(t)\bigr), 
\] 
we have $\Hh x\in C([0,\infty);\mathrm H^1((0,1);\C^n)$. In particular, $\CC x$ is continuous. Together with $g(0)=\CC x_0$, this implies that $\tilde y$ is continuous. Define $z_j$ by \eqref{eq:solution-correspondence} and set $Z=(x,z_1,\ldots,z_r)$. Then $Z\in C([0,\infty);X_{\tau})$ and $Z(0)=Z_0$. We show that $Z$ is a mild solution of \eqref{eq:closedloop_system}. For $t\geq0$, let 
\[ \overline x(t)=\int_0^t x(s)\,\mathrm ds,\qquad \overline z_j(t)=\int_0^t z_j(s)\,\mathrm ds. 
\] 
By integration of the plant equation, we obtain $\overline x(t)\in D(\A)$ and 
$\A\overline x(t)=x(t)-x_0$. Moreover, 
\[ 
\overline z_j(\zeta,t) =\int_{-\tau_j\zeta}^{t-\tau_j\zeta} \tilde y(s)\,\mathrm ds.
\] 
Hence, $\overline z_j(t)\in\mathrm H^1((0,1);\C^m)$ and 
\[ 
-\frac{1}{\tau_j} \frac{\partial\overline z_j}{\partial\zeta}(\zeta,t) =\tilde y(t-\tau_j\zeta)-g(-\tau_j\zeta) =z_j(\zeta,t)-z_j(\zeta,0).
\]
Integrating the boundary conditions of the delay system yields
\[ 
\overline z_j(0,t)=\CC\overline x(t), \qquad j=1,\ldots,r, 
\] 
and
\[ 
\BB\overline x(t)+K_0\CC\overline x(t) +\sum_{j=1}^rK_j\overline z_j(1,t)=0.
\] 
Consequently, 
\[ 
\overline Z(t):=\int_0^t Z(s)\,\mathrm ds \in D(\A_{\tau}) 
\] 
and $\A_{\tau}\overline Z(t)=Z(t)-Z_0$. Thus $Z$ is a mild solution of \eqref{eq:closedloop_system} and, by uniqueness of mild solutions,
\[ 
Z(t)=T_{\tau}(t)Z_0,\qquad t\geq0.
\] 
Since $Z_0\in D(\A_{\tau})$, it follows that $Z$ is also a classical solution. 

\item[\rm (ii)]
Let $Z=(x,z_1,\ldots,z_r)$ be a classical solution of \eqref{eq:closedloop_system} with initial state $Z_0$. By the definition of $\A_{\tau}$, we have 
\[ 
x\in C^1([0,\infty);X),\qquad x(t)\in D(\A),\qquad \dot x(t)=\A x(t). 
\] 
Furthermore, each $z_j$ satisfies 
\[ 
\partial_t z_j=-\tau_j^{-1}\partial_\zeta z_j, \qquad z_j(0,t)=\CC x(t),\qquad z_j(\zeta,0)=g(-\tau_j\zeta). 
\]
Since 
\[ 
z_j\in C([0,\infty);\mathrm H^1((0,1);\C^m)) \cap C^1([0,\infty);\mathrm L^2((0,1);\C^m)), \]
the method of characteristics gives 
$z_j(\zeta,t)=\tilde y(t-\tau_j\zeta)$.  Substituting this identity into the boundary condition 
\[ 
\BB x(t)+K_0\CC x(t) +\sum_{j=1}^r K_jz_j(1,t)=0
\] 
shows that $x$ satisfies \eqref{eq:delayed-feedback}. Hence, $x$ is a classical solution of \eqref{eqn:pHS} with delayed boundary feedback. 

\item[\rm (iii)]
 Since $Z_0\in D(\A_{\tau})$, the function $Z(t)=T_{\tau}(t)Z_0$ is the unique classical solution of \eqref{eq:closedloop_system}. By \textup{(ii)}, its first component is a classical solution of \eqref{eqn:pHS} with delayed boundary feedback. Uniqueness follows from \textup{(i)}. 
\end{itemize}
\end{proof}

\section{Delay-independent exponential stability}
\label{sec:delay-independent}

In this section, we investigate the exponential stability of the system \eqref{eq:closedloop_system}. We begin by introducing the definition of exponential stability, and then we formulate an assumption that will play a crucial role in establishing the desired stability result. 

\begin{definition}
Suppose that $A_\tau$ generates a $C_0$-semigroup
$(T_\tau(t))_{t\geq 0}$ on $X_\tau$.
The system \eqref{eq:closedloop_system} is said to be
exponentially stable if there exist constants
$M\geq 1$ and $\omega>0$ such that every mild
solution $Z$ satisfies
$$
    \|Z(t)\|_{X_\tau}
    \leq Me^{-\omega t}\|Z(0)\|_{X_\tau},
    \qquad t\geq 0.
$$
\end{definition}

To establish exponential stability, we first consider the dissipation property induced by the strict LMI condition, namely $\mathcal M_Q>0$, which produces dissipation in the present and delayed boundary outputs. To convert this dissipation into exponential stability, we use an endpoint property of first-order port-Hamiltonian systems. 
\medskip\\
For $a\in\{0,1\}$, define
\[
  E_1:=\begin{bmatrix}I_n&0\end{bmatrix},
  \qquad
  E_0:=\begin{bmatrix}0&I_n\end{bmatrix},
\]
so that $E_a\begin{pmatrix}
           q(1)\\ q(0)
       \end{pmatrix}=q(a)$.

\begin{assumption}
\label{ass:boundary-detectability}
There exist $a\in\{0,1\}$ and $c_{\rm d}>0$ such that
\begin{equation}
  \|(\Hh x)(a)\|^2
  \le c_{\rm d}\bigl(\|\BB x\|^2+\|\CC x\|^2\bigr),
  \qquad x\in D(\A).
  \label{eq:boundary-detectability}
\end{equation}
\end{assumption}

\begin{remark}
Assumption~\ref{ass:boundary-detectability} is widely employed in the literature to derive exponential stabilization results for the considered port-Hamiltonian systems \eqref{eq:plant-operator}--\eqref{eq:boundary-operators}; see, e.g., \cite{Augner2019,AugJac:14,RamLeGottMaccZwart:2014,RAMIREZ_2017}
\end{remark} 

The next lemma demonstrates that Assumption \ref{ass:boundary-detectability} can be checked directly from the boundary matrices.

\begin{lemma}
Fix $a\in\{0,1\}$.  The following assertions are equivalent.
\begin{enumerate}[label={\rm (\roman*)},leftmargin=2.2em]
\item There is $c_{\rm d}>0$ such that \eqref{eq:boundary-detectability} holds.
\item There is $c_{\rm d}>0$ such that
\[
  \|E_av\|^2\le c_{\rm d}
  \bigl(\|W_{B,1}v\|^2+\|W_Cv\|^2\bigr),
  \qquad v\in\ker W_{B,2}.
\]
\item
$\ker\begin{bmatrix}W_{B,1}\\W_{B,2}\\W_C\end{bmatrix}
  \subseteq \ker E_a$.
\item
$\rank\begin{bmatrix}W_{B,1}\\W_{B,2}\\W_C\end{bmatrix}
  = \rank\begin{bmatrix}W_{B,1}\\W_{B,2}\\W_C\\E_a\end{bmatrix}$.

\end{enumerate}
\end{lemma}

\begin{proof}
First, note that every $v=(v_1,v_0)\in\C^{2n}$ is the boundary trace of some function $q$ in $\mathrm H^1$. Such a function is given by the affine interpolation of the boundary traces. If $v\in\ker W_{B,2}$, then $x=\Hh^{-1}q$ belongs to $D(\A)$.  Hence (i) and (ii) are equivalent.

On the finite-dimensional space $\ker W_{B,2}$, an estimate of the form in (ii) holds if and only if every vector annihilated by $W_{B,1}$ and $W_C$ is also annihilated by $E_a$.  This is exactly (iii).  Finally, the kernel inclusion in (iii) is equivalent to the row space of $E_a$ being contained in the row space of the matrix above it, which is equivalent to (iv).
\end{proof}

Throughout the remainder of this section, we assume that $a=1$. 
To prove the exponential stability of the port-Hamiltonian system with delayed boundary conditions, we introduce the function $V_{\varepsilon}$ given by
$$ V_{\varepsilon}(t) = \frac{1}{2}\|\Z(t)\|_{X_{\tau}}^{2} + \sum_{j=0}^{r}  \varepsilon_{j} w_j(t), \qquad \varepsilon_j>0, \quad j=0,\cdots,r, $$
where $\Vert \cdot\Vert_{X_\tau}$ is the norm induced
 by \eqref{eq:augmented-inner-product} and
\begin{align*}
    w_0(t) &= \frac{1}{2}\int_0^1 m(\zeta) x(\zeta,t)^* P_1^{-1}  x(\zeta,t) d\zeta, \qquad m \in C^{1}([0,1];\R), \\ 
    w_j(t) &= \frac{\tau_j}{2}  \int_0^1 m_{j}(\rho) z_j(\rho)^* Q_jz_j(\rho) d\rho, \qquad m_{j} \in C^{1}([0,1];\R) .
\end{align*} 
Since $m, m_{j} \in \mathrm C^{1}([0,1];    \mathbb R)$, we have
\begin{align*}
\left| w_0(t) \right| &\le
\frac{\|m\|_{\infty} \|P_1^{-1}\|}{2h_{-}} \| x(t)\|_{X}^2, \\
\left|w_j(t)\right| &\le \frac{\|m_{j}\|_{\infty}}{2} \left(\tau_j \int_0^1  z_j(\rho)^* Q_jz_j(\rho) d\rho\right), \qquad j=1,\cdots,r  .
\end{align*}
Furthermore, for $\varepsilon^+ := \displaystyle\max_{0\leq j\leq r} \varepsilon_{j} < \frac{1}{c_0}$, we obtain
\begin{equation}\label{eq:V(t)}
  \frac{  \mu}{2} \|\Z(t)\|_{X_{\tau}}^{2} \leq V_{\varepsilon}(t) \leq \frac{\nu}{2} \|\Z(t)\|_{X_{\tau}}^{2},
\end{equation}
where
$$ \mu :=1- \varepsilon^+ c_0,  \qquad \nu:=1+ \varepsilon^+ c_0, \qquad \text{and} \qquad c_0:=\max \left\{\frac{ \|m\|_{\infty} \|P^{-1}_1\|}{h_{-}}, \, \hspace{0.5mm}   \displaystyle\max_{1\leq j\leq r}\|m_j\|_{\infty} \right\}.$$
Hence, $V_{\varepsilon}(t)$ is nonnegative for all $\varepsilon^+ \in (0,\frac{1}{c_0})$.

\begin{theorem}
\label{thm:explicit-decay}
Let Assumption \ref{ass:plant} and Assumption \ref{ass:boundary-detectability} hold, with $a=1$. Suppose that \eqref{eq:phs_og} is a port-Hamiltonian system and there exist $Q_j=Q_j^*>0$, $j=1,\ldots,r$, such that $\mathcal M_Q>0$.
Let $m,m_j\in \mathrm{C}^1([0,1];\mathbb{R})$, $j=1,\ldots,r$, satisfy
$$ m(1)>0,\qquad m(0)\geq 0, $$
and
$$ m_j(1)\geq 0,\qquad m_j(0)\geq 0,\qquad
m_j'<0\quad\text{on }[0,1],\qquad j=1,\ldots,r. $$
We define
\begin{align*}
  \eps_Q&:=\lambda_{\min}(\mathcal M_Q),\quad 
  \Kcl:=\begin{bmatrix}K_0&K_1&\cdots&K_r\end{bmatrix}, \quad
  q_{\Sigma,\varepsilon} := \sum_{j=1}^r \varepsilon_{j} m_{j}(0) \lambda_{\max}(Q_j), \\
  F_m(\zeta) &:= m^\prime(\zeta) \mathcal{H}(\zeta) - m(\zeta) G(\zeta), \quad  G(\zeta) := \mathcal{H}'(\zeta) + 2\He(P_1^{-1}P_0(\zeta)\mathcal{H}(\zeta)) . 
\end{align*}
If there exists $c_{m} >0 $ such that
\begin{equation}\label{eqn:lambda_min(F_m)}
        \underset{\zeta \in [0,1]}{\rm ess \inf } \, {\lambda_{\min} (F_m(\zeta))}\geq c_{m},
\end{equation}
then there exist $M \ge 1$ and $\omega >0$ such that every mild solution of \eqref{eq:closedloop_system} satisfies
\begin{equation}
  \|\Z(t)\|_{X_\tau}
  \le
  M e^{-\omega t}\|\Z(0)\|_{X_\tau} ,
  \qquad t\ge0 .
  \label{eq:full-state-decay}
\end{equation}

\end{theorem}

\begin{proof}
Since $M_Q>0$, Proposition \ref{prop:generation} (iii) implies that $\mathcal A_\tau$ generates a contraction semigroup on $X_\tau$. We first establish the decay estimate for classical solutions.
Along the classical solution of \eqref{eq:closedloop_system}, the Lyapunov function $V_{\varepsilon}$ is continuously differentiable and its time derivative is given by 
$$ \frac{\rm d}{\rm dt} V_{\varepsilon}(t)= \frac{1}{2}\frac{\rm d}{\rm d t} \|\Z(t)\|_{X_{\tau}}^{2} +  \sum_{j=0}^{r} \varepsilon_{j} \frac{\rm d}{\rm dt} w_j(t) . $$
We calculate
\begin{align*}
\frac{\rm d}{\rm dt} w_0(t)
&= \frac{1}{2} \int_0^1 x(\zeta,t)^* \left( m(\zeta)\mathcal{H}(\zeta)^\prime - m^\prime(\zeta) \Hh(\zeta) + 2m(\zeta) \He\left(P_1^{-1}P_0(\zeta)\mathcal{H}(\zeta)\right) \right) x(\zeta,t) \, d\zeta \\
& \qquad +\frac{1}{2} \left[ m(\zeta) x(\zeta,t)^* \mathcal{H}(\zeta) x(\zeta,t) \right]_{\zeta=0}^{\zeta=1} \\
&= - \frac{1}{2} \int_0^1 x(\zeta,t)^*  F_m(\zeta)x(\zeta,t) \, d\zeta  + \frac{1}{2} \left[ m(\zeta) x(\zeta,t)^*  \mathcal{H}(\zeta) x(\zeta,t) \right]_{\zeta=0}^{\zeta=1} ,
\end{align*}
and for $j=1,\cdots,r,$ we have
\begin{align*}
\frac{\rm d}{ \rm dt} w_j(t)
&= \tau_j \int_0^1 m_{j}(\zeta) \Re\left(
z_j(\zeta,t)^* Q_j \dot z_j(\zeta,t) \right) \, d\zeta \\
&= - \int_0^1 m_{j}(\zeta) \Re\left( z_j(\zeta,t)^* Q_j 
\frac{\partial z_j(\zeta,t)}{\partial \zeta} \right) d\zeta\\
&= -\frac{1}{2} \int_0^1 m_{j}(\zeta) \frac{\partial}{\partial \zeta} \left( z_j(\zeta,t)^* Q_j z_j(\zeta,t) \right) \, d\zeta\\
&= -\frac{1}{2} \left[ m_{j}(\zeta) z_j(\zeta,t)^* Q_j z_j(\zeta,t) \right]_{0}^{1} +\frac{1}{2} \int_0^1 m_{j}^\prime(\zeta) z_j(\zeta,t)^* Q_j z_j(\zeta,t) \, d\zeta .
\end{align*}
Using \eqref{eqn:lambda_min(F_m)} and the uniform upper bound
on $\mathcal H$, we obtain
\begin{align*}
\displaystyle \sum_{j=0}^r \varepsilon_{j} \frac{\rm d}{\rm dt} w_{j}(t)
    &\le  \frac{\varepsilon_{0}}{2} m(1) x(1,t)^*  \mathcal{H}(1) x(1,t) - \frac{\varepsilon_{0}}{2} m(0) x(0,t)^*  \mathcal{H}(0) x(0,t) - \frac{\varepsilon_{0} c_{m}}{2h_{+}} \|x\|_{X}^{2} \\
    &\qquad  - \frac{1}{2}\displaystyle\sum_{j=1}^{r} \varepsilon_{j} \left[ m_{j}(1) z_{j}(1,t)^* Q_{j} z_{j}(1,t) - m_{j}(0) z_{j}(0,t)^* Q_{j} z_{j}(0,t)\right] \\
    &\qquad + \frac{1}{2} \displaystyle\sum_{j=1}^{r} \varepsilon_{j} \int_{0}^{1} m_{j}^\prime(\zeta) z_j(\zeta,t)^* Q_j z_j(\zeta,t)\, d\zeta .
\end{align*}
Since for $j=1,\cdots,r$, we have $m_{j}(1) \ge 0$, $m(0) \ge0$, $Q_{j}$ are positive definite and $\Hh$ is coercive, it follows that 
\begin{align*}
    \displaystyle \sum_{j=0}^r \varepsilon_{j} \frac{\rm d}{\rm dt} w_{j}(t)
    &\le  \frac{\varepsilon_{0} m(1)}{2} x(1,t)^* \mathcal{H}(1) x(1,t) - \frac{\varepsilon_{0} c_{m}}{2h_{+}} \|x\|_{X}^{2} +\frac{1}{2} \displaystyle\sum_{j=1}^{r} \varepsilon_{j} m_{j}(0) z_{j}(0,t)^* Q_{j} z_{j}(0,t) \\
    &\qquad + \frac{1}{2} \displaystyle\sum_{j=1}^{r} \varepsilon_{j} \int_{0}^{1} m_{j}^\prime(\zeta) z_j(\zeta,t)^* Q_j z_j(\zeta,t)\, d\zeta .
\end{align*}
Using Assumption \ref{ass:boundary-detectability} with $a=1$, there exists $c_d>0$ such that
\begin{align}
\displaystyle \sum_{j=0}^r \varepsilon_{j} \frac{\rm d}{\rm dt} w_{j}(t)
&\le  c_{d} \frac{\varepsilon_{0} m(1)}{2h_{-}} \left( \Vert u(t)\Vert^2 + \Vert y(t)\Vert^2 \right) + \frac{1}{2}\displaystyle\sum_{j=1}^{r} \varepsilon_{j} m_{j}(0) y(t)^* Q_j y(t) - \frac{\varepsilon_{0} c_{m}}{2h_{+}}  \|x\|_{X}^{2} \nonumber \\
&\qquad +  \frac{1}{2}\displaystyle\sum_{j=1}^{r} \varepsilon_{j} \int_{0}^{1} m_{j}^\prime(\zeta) z_{j}(\zeta,t)^* Q_{j} z_{j}(\zeta,t) \, d\zeta \nonumber \\
%%%%%%%%%%%
&\le c_{d} \frac{\varepsilon_{0} m(1)}{2h_{-}} \left( \Vert u(t)\Vert^2 + \Vert y(t)\Vert^2 \right) + \frac{1}{2}\displaystyle\sum_{j=1}^{r} \varepsilon_{j} m_{j}(0) y(t)^* Q_j y(t) \nonumber \\
&\qquad - \min\left\{ \frac{\varepsilon_{0} c_{m}}{2h_{+}}, \underset{1\leq j \leq r}{\min} \frac{\eps_{j}}{2}\left(-\frac{\underset{\zeta \in [0,1]}{\max} m_{j}^\prime(\zeta)}{\tau_j}\right)  \right\} \|\Z(t)\|_{X_{\tau}}^{2} \nonumber \\
%%%%%%%%%%
&\le \frac{\varepsilon_{0} m(1) c_d}{2h_{-}}  \left( \| K_0 y(t) +\displaystyle\sum_{j=1}^r K_j z_j(1,t)\|^2 + \|y(t)\| ^2 \right) +  \frac{q_{\Sigma,\varepsilon}}{2} \|y(t)\|^2  - c_{1,\eps}  \|\Z(t)\|_{X_{\tau}}^{2} \nonumber \\ 
%%%%%%%%
&\le \frac{\varepsilon_{0} m(1) c_d}{h_{-}} \left(\| K_0 y(t)\|^2 + r \sum_{j=1}^r \| K_j z_j(1,t) \|^2 + \frac{1}{2} \|y(t)\|^2 \right) +  \frac{q_{\Sigma,\varepsilon}}{2}  \|y(t)\|^{2 } -  c_{1,\eps}  \|\Z(t)\|_{X_{\tau}}^{2} \nonumber \\
%%%%%%%%%
&\le \left( \frac{\varepsilon_{0} m(1) c_d}{h_{-}}  \left( \|K_0\|^2 + \frac{1}{2} \right) +  \frac{q_{\Sigma,\varepsilon}}{2} \right) \|y(t)\|^2 + \frac{\varepsilon_{0} m(1) c_d r}{h_{-}} \|\Kcl \|^2 \sum_{j=1}^r \|z_j(1,t)\|^2 - c_{1,\eps} \|\Z(t)\|_{X_{\tau}}^{2} \nonumber \\
%%%%%%%%%
&\leq c_{2,\varepsilon} \left(\Vert y(t) \Vert^2+ \displaystyle \sum_{j=1}^r \Vert z_j(1,t)\Vert^2\right) - c_{1,\eps} \|\Z(t)\|_{X_{\tau}}^{2} \nonumber\\
%%%%%%%%%
&\leq c_{2,\varepsilon}  \Vert \eta(t)\Vert^2 -  c_{1,\eps} \|\Z(t)\|_{X_{\tau}}^{2},  \label{eq:dot_wi}
\end{align}
where 
\begin{align}
    c_{1,\eps} &:= \min\left\{ \frac{ \varepsilon_{0} c_{m}}{2h_{+}}, \underset{1\leq j \leq r}{\min} \frac{\eps_{j}}{2{\tau_j}} \left(-\underset{\zeta \in [0,1]}{\max} m_{j}^\prime(\zeta)\right) \right\} , \nonumber\\
    c_{2,\eps} &:= \max \left\{ \varepsilon_{0}\frac{m(1)c_d }{h_{-}} \left(\|K_0 \|^2 + \frac{1}{2} \right) + \frac{q_{\Sigma,\varepsilon}}{2}, \, \varepsilon_{0}\frac{ m(1) c_dr}{h_{-}}  \|\Kcl\|^2 \right\}, \label{eqn:eqn_c_{2,eps}} 
\end{align}
and \[
\eta(t)=
\begin{pmatrix}
y(t)\\
z_1(1,t)\\
\vdots\\
z_r(1,t)
\end{pmatrix}.
\]
Moreover, by \eqref{eq:augmented-dissipation}, we have
$$
\frac{1}{2}\frac{d}{dt}\Vert Z(t)\Vert_{X_\tau}^2
\leq -\eta(t)^*M_Q\eta(t)
\leq -\varepsilon_Q\|\eta(t)\|^2.
$$
Combining this estimate with \eqref{eq:dot_wi}, we obtain
$$
\frac{d}{dt}V_\varepsilon(t)
\leq
-(\varepsilon_Q-c_{2,\varepsilon})
\|\eta(t)\|^2
-c_{1,\varepsilon}\|Z(t)\|_{X_\tau}^2.
$$
For $c_{2,\eps} < \eps_Q$ and $0<\varepsilon^+ <\frac{1}{c_0}$, it follows from \eqref{eq:V(t)} that
\begin{equation*}
\frac{\rm d}{\rm dt} V_{\varepsilon}(t) \le -c_{1,\eps}  \|\Z(t)\|_{X_{\tau}}^{2}
\le -\frac{2c_{1,\eps} }{\nu} V_{\varepsilon}(t).
\end{equation*}
Applying Grönwall's inequality, we obtain 
$$ V_{\varepsilon}(t) \leq e^{-\alpha t} V_{\varepsilon}(0), $$
where $\alpha := \frac{2c_{1,\eps}}{\nu}>0$.
\vspace{2mm}\\
By \eqref{eq:V(t)}, it follows that 
$$  \|\Z(t)\|_{X_{\tau}}^{2}\leq \frac{\nu}{\mu}e^{-\alpha t}\|\Z(0)\|_{X_{\tau}}^{2}. $$
Consequently,
\[
\|Z(t)\|_{X_{\tau}}
\leq
M e^{-\omega t}\|Z(0)\|_{X_{\tau}},
\qquad t\geq0,
\]
where
\[
M:=\sqrt{\frac{\nu}{\mu}},
\qquad
\omega:=\frac{c_{1,\eps}}{\nu}>0.
\]
By density of $D(A_\tau)$ in $X_\tau$, the above
estimate extends by continuity to all
$Z_0\in X_\tau$.
\end{proof}

\begin{remark}
\begin{enumerate}[label={\rm (\roman*)},leftmargin=2.2em]
\item The above theorem remains valid when Assumption \ref{ass:boundary-detectability} holds with $a=0$, provided that the conditions $m(1)>0$ and $m(0)\geq 0$ are replaced by $m(1)\leq 0$ and $m(0)<0$, respectively.
The proof proceeds analogously, with $m(1)$ replaced by $\vert m(0) \vert$ in the definition of $c_{2,\varepsilon}$ in \eqref{eqn:eqn_c_{2,eps}}. 

\item Since $Q_j>0$, the Schur complement gives the equivalent form
\begin{equation}
  \mathcal M_Q>0
  \quad\Longleftrightarrow\quad
  \He K_0-\frac12\sum_{j=1}^r
  \left(Q_j+K_jQ_j^{-1}K_j^*\right)>0.
  \label{eq:strict-schur}
\end{equation}
The analogous equivalence with $\ge0$ holds for the non-strict LMI.

\item The multiplier approach is a classical technique in stability analysis, in which a suitably chosen multiplier function is used to derive energy estimates and establish exponential stability \cite{MoraMorris2024}. For the choice 
$$ m(\zeta)=e^{\beta \zeta}, \qquad \text{with} \qquad \beta > h_{-}^{-1}\max \left \{0, \underset{\zeta \in [0,1]}{\rm ess \sup} \lambda_{\max}(G(\zeta))\right\}, $$
and $m_j(\zeta)=1-\zeta,$  the multiplier conditions of Theorem \ref{thm:explicit-decay} are satisfied, which allows us to conclude exponential stability. 
If $a=0$ in Assumption \ref{ass:boundary-detectability}, then a possible choice of $m$ is 
$$ m(\zeta)=-e^{-\beta \zeta}, \qquad \text{with} \qquad \beta > h_{-}^{-1} \max\left\{ 0,\underset{\zeta \in [0,1]}{-\rm ess \inf} \lambda_{\min}(G(\zeta))\right\} .$$
\end{enumerate}
\end{remark}

In the following, we consider the case that $K_j$ and $Q_j$ are scalar multiples of the identity. 
\begin{corollary}
\label{cor:scalar-weights}
Suppose that \eqref{eq:phs_og} is a port-Hamiltonian system and let
\[
  K_0=k\mu_0I_m,
  \qquad
  K_j=k\mu_jI_m,
  \qquad k>0,\quad \mu_0>0,\quad \mu_j>0\ j=1,\ldots,r.
\]
\begin{enumerate}[label=(\roman*),leftmargin=2.2em]
\item If $\mu_0\ge \displaystyle\sum_{j=1}^r\mu_j$, then the closed-loop operator generates a contraction semigroup for every positive delay vector.
\item If $\mu_0> \displaystyle\sum_{j=1}^r\mu_j$ and Assumption~\ref{ass:boundary-detectability} holds, then this semigroup is exponentially stable for every positive delay vector.
\end{enumerate}
If $\mu_0+ \displaystyle\sum_{j=1}^r\mu_j=1$, these conditions become $\mu_0\ge\tfrac12$ and $\mu_0>\tfrac12$, respectively.
\end{corollary}

\begin{proof}
Choose $Q_j=k\mu_jI_m$. The Schur complement in \eqref{eq:strict-schur} reduces to
\[
  k\left(\mu_0- \displaystyle\sum_{j=1}^r\mu_j\right)I_m.
\]
Part~(i) follows from Proposition~\ref{prop:generation}, and part~(ii) follows from Theorem~\ref{thm:explicit-decay}.
\end{proof}

The equality case $\mu_0=\displaystyle\sum_j\mu_j$, including $\mu_0=\frac{1}{2}$ for normalized weights, yields only a positive semidefinite dissipation matrix. It therefore gives contractivity, but the strict-output estimate used in Theorem~\ref{thm:explicit-decay} is unavailable.  Exponential stability at equality may still hold for particular delay values and can be tested by the frequency-domain criterion below.

\section{Delay-dependent exponential stability}
\label{sec:frequency}

We characterize exponential stability for a fixed delay vector $\tau\in(0,\infty)^r$ under the assumption that $\A_{\tau}$ generates a $C_0$-semigroup. To this end, we consider for $s\in\C$ the fundamental matrix $\Phi_s:[0,1]\rightarrow\mathbb{C}^{n\times n}$ which satisfies by definition  
\begin{equation} 
\Phi_s'(\zeta) =P_1^{-1}\bigl(s\Hh(\zeta)^{-1}-P_0(\zeta)\bigr)\Phi_s(\zeta), \qquad \Phi_s(0)=I_n.
\label{eq:fundamental-matrix} 
\end{equation} 
 Set 
 \begin{equation*} 
 K_{\tau}(s)=K_0+\sum_{j=1}^rK_je^{-s\tau_j}, 
 \end{equation*} 
 and define the characteristic matrix 
 \begin{equation*}
 \Delta_{\tau}(s) 
 =\begin{bmatrix} W_{B,1}+K_{\tau}(s)W_C\\ W_{B,2} \end{bmatrix}\begin{bmatrix}\Phi_s(1)\\I_n\end{bmatrix}\in\C^{n\times n}. 
 \end{equation*}

\medskip
The following estimate is used to establish exponential stability via the Gearhart--Huang--Prüss theorem, see \cite[Proposition~2.12]{AugJac:14}.
\begin{lemma}\label{lem:endpoint-aiep} 
Consider $P_0,P_1$ and $\mathcal{H}$ satisfying Assumption~\ref{ass:plant}. Then for every $b\geq0$ there is $C_b>0$ such that, for all $s\in\C$ with $|\Re s|\leq b$, $a\in[0,1]$, $c\in\C^n$ and all $f\in\mathrm L^2((0,1);\C^n)$, the solution of 
\begin{equation} 
q'=P_1^{-1}(s\Hh^{-1}-P_0)q-P_1^{-1}f, \qquad q(a)=c, 
\label{eq:spatial-resolvent-ode} 
\end{equation} 
satisfies 
\begin{equation}
\|q\|_{\mathrm L^\infty} \leq C_b(\|c\|+\|f\|_{\mathrm L^2}). \label{eq:uniform-propagation}
\end{equation} 
Consequently, the fundamental matrix given by \eqref{eq:fundamental-matrix} satisfies
\begin{equation} 
\sup_{\substack{|\Re s|\leq b\\a,\zeta\in[0,1]}} \|\Phi_s(\zeta)\Phi_s(a)^{-1}\|<\infty. \label{eq:strip-fundamental-bound} 
\end{equation}
Moreover, for every fixed $\zeta\in[0,1]$, the entries of $\Phi_s(\zeta)$ are entire functions of $s$. 
\end{lemma} 

\begin{proof} 
The coefficients in \eqref{eq:spatial-resolvent-ode} are essentially bounded for fixed $s$, so the initial value problem \eqref{eq:spatial-resolvent-ode} has a unique 
solution $q\in\mathrm H^1((0,1);\mathbb{C}^n)$. Set $e=q^*\Hh^{-1}q$. 
Since $\Hh^{-1}\in\mathrm W^{1,\infty}((0,1);\mathbb C^{n\times n})$ and for all $\zeta\in[0,1]$
\[ 
h_+^{-1}\|q(\zeta)\|^2\leq e(\zeta) \leq h_-^{-1}\|q(\zeta)\|^2, 
\] 
the function $e$ is absolutely continuous. Differentiating almost everywhere gives 
\[ 
e'=2\Re(s)\,q^*\Hh^{-1}P_1^{-1}\Hh^{-1}q -2\Re(q^*\Hh^{-1}P_1^{-1}P_0q)+q^*(\Hh^{-1})'q-2\Re(q^*\Hh^{-1}P_1^{-1}f). 
\]
The matrix $\Hh^{-1}P_1^{-1}\Hh^{-1}$ is Hermitian, so this identity depends only on $\Re s$. 
Boundedness of the coefficients and Young's inequality therefore give constants $A_b,B>0$, independent of $\Im s$, such that
\[ 
|e'|\leq A_be+B\|f\|^2 \qquad \text{for all $|\Re s|\leq b$.} 
\]
Grönwall's inequality, applied forwards or backwards from $a$, yields 
\[ e(\zeta)\leq e^{A_b|\zeta-a|} \left(e(a)+B\int_{\min\{a,\zeta\}}^{\max\{a,\zeta\}} \|f(\xi)\|^2\,{\rm d}\xi\right). 
\] 
This proves \eqref{eq:uniform-propagation}. Uniqueness of the homogeneous initial value problem, i.e.\ \eqref{eq:spatial-resolvent-ode} with $f=0$, implies that $\Phi_s(a)$ is invertible. Applying the previous estimates with $f=0$ proves \eqref{eq:strip-fundamental-bound}.
\medskip\\
To establish the analyticity of $s\mapsto\Phi_s(\zeta)$ for fixed $\zeta\in[0,1]$, we use the Picard iteration for the integral equation 
\begin{equation}
\label{eq:integral}    
\Phi_s(\zeta) =I_n+\int_0^\zeta D_s(\xi)\Phi_s(\xi)\,{\rm d}\xi, \quad D_s(\zeta) :=P_1^{-1}\bigl(s\Hh(\zeta)^{-1}-P_0(\zeta)\bigr).
\end{equation}
To this end, define recursively 
\[ 
U_0(s,\zeta):=I_n,\qquad U_{k+1}(s,\zeta) :=\int_0^\zeta D_s(\xi)U_k(s,\xi)\,{\rm d}\xi, \qquad k\geq0.
\]
Since $D_s(\zeta)$ depends affinely on $s$, it follows by induction that, for every fixed $\zeta\in[0,1]$, $U_k(s,\zeta)$ is a matrix-valued polynomial in $s$ of degree at most $k$. Let $K\subseteq\C$ be compact and choose $L>0$ such that 
$\displaystyle\sup_{s\in K}\|D_s\|_{\mathrm L^\infty}\leq L$. By induction, we obtain 
\[ 
\|U_k(s,\zeta)\| \leq\frac{L^k\zeta^k}{k!}, \qquad s\in K,\quad \zeta\in[0,1]. 
\] 
Indeed, if the estimate holds for some $k\geq0$, then
\[ 
\|U_{k+1}(s,\zeta)\| \leq L\int_0^\zeta\frac{L^k\xi^k}{k!}\,{\rm d}\xi =\frac{L^{k+1}\zeta^{k+1}}{(k+1)!}. 
\]
Consequently, the series $\displaystyle\sum_{k=0}^\infty U_k(s,\zeta) $ 
converges uniformly on $K\times[0,1]$. By the recursive definition of $U_k$, its limit satisfies the integral equation above. Uniqueness of the solution of the integral equation \eqref{eq:integral} therefore implies
\[ 
\Phi_s(\zeta)=\sum_{k=0}^\infty U_k(s,\zeta).
\] 
Since locally uniform limits of holomorphic functions are holomorphic \cite[Theorem~VII.2.1]{Conway1978},
we conclude that $s\mapsto\Phi_s(\zeta)$ is entire for every $\zeta\in[0,1]$.
\end{proof} 

We introduce the maximal augmented operator 
\[ 
\A_{\max,\tau} Z =\bigl(P_1(\Hh x)'+P_0\Hh x, -\tau_1^{-1}z_1',\ldots,-\tau_r^{-1}z_r'\bigr), \] on
\[ 
D(\A_{\max,\tau})=\{(x,z_1,\ldots,z_r)\in X_{\tau}:{} \Hh x\in\mathrm H^1((0,1);\C^n),z_j\in\mathrm H^1((0,1);\C^m),\ j=1,\ldots,r\}. 
\] 
Thus, $\A_{\tau}$ is the restriction obtained by imposing the boundary conditions from Section~\ref{sec:setting}. 
\medskip\\
We write $\Gamma(q):=(q(1)^\top,q(0)^\top)^\top$ for the vector of boundary traces of
$q\in\mathrm H^1((0,1);\C^n)$. Setting $q=\Hh x$ and $y=W_C\Gamma(q)$,
these boundary conditions become
\begin{equation} 
\begin{bmatrix} (W_{B,1}+K_0W_C)\Gamma(q)+\sum_jK_jz_j(1)\\ W_{B,2} \Gamma(q) \end{bmatrix}=0, \qquad z_j(0)=y\quad \text{for all $j=1,\ldots,r$.}
\label{eq:frequency-domain-conditions} 
\end{equation}
\begin{proposition} \label{prop:characteristic-resolvent} 
Let Assumption~\ref{ass:plant} hold  and assume that the operator $\A_\tau$ defined in \eqref{eq:augmented-generator} has a nonempty resolvent set. Then $\A_\tau$ is closed and densely defined, and for every $s\in\C$, 
\begin{equation} 
s\in\rho(\A_\tau) \quad\Longleftrightarrow\quad \det\Delta_\tau(s)\ne0.
\label{eq:characteristic-resolvent-equivalence} 
\end{equation} 
Furthermore, every zero of $\det\Delta_\tau$ is an eigenvalue of $\A_\tau$. Moreover, for all $b\geq0$ there is a constant $C_b>0$ such that, for all $s\in\rho(\A_\tau)$ with $|\Re s|\leq b$, 
\begin{align} 
\|(s-\A_\tau)^{-1}\| &\leq C_b\bigl(1+\|\Delta_\tau(s)^{-1}\|\bigr),
\label{eq:strip-resolvent-bound}\\ 
\|\Delta_\tau(s)^{-1}\| &\leq C_b\bigl(1+\|(s-\A_\tau)^{-1}\|\bigr).
\label{eq:strip-characteristic-bound} 
\end{align} 
\end{proposition} 
\begin{proof} 
First, we prove the closedness and density of $\mathcal A_\tau$.  
The domain $D(\mathcal{A}_\tau)$ contains every state $x$ for which $q=\Hh x$ and the $z_j$ are smooth and compactly supported in $(0,1)$. These states are dense in $X_\tau$ since multiplication by $\Hh$ is boundedly invertible on $\mathrm L^2((0,1);\mathbb C^n)$.
\medskip\\
To prove closedness, let $Z_k\in D(\A_\tau)$, $Z_k\to Z$ and $\A_\tau Z_k\to F$ in $X_\tau$. Writing $q_k=\Hh x_k$ and $\A_\tau Z_k=(f_k,g_{1,k},\ldots,g_{r,k})$, we have 
\begin{align}
\label{eq:derivative_identity}
q_k'=P_1^{-1}(f_k-P_0q_k),\qquad z_{j,k}'=-\tau_jg_{j,k}. 
\end{align} 
Thus, by completeness of the respective $\mathrm H^1$
spaces, $q_k$ and $z_{j,k}$ converge in $\mathrm H^1$.
By continuity of the trace operators, their boundary
traces converge, so the boundary conditions pass to the limit. Hence, \eqref{eq:derivative_identity} implies $Z\in D(\A_\tau)$ and $\A_\tau Z=F$. 
\medskip\\
Next, we prove the characterization of the resolvent set \eqref{eq:characteristic-resolvent-equivalence}. Fix $s\in\C$ and $F=(f,g_1,\ldots,g_r)\in X_\tau$. We first solve the differential equations in $(s-\A_\tau)Z=F$, leaving the initial value $c=q(0)$ of the plant undetermined. By \eqref{eq:spatial-resolvent-ode}, 
\begin{equation} q=\Phi_s c+q_f,\qquad q_f(0)=0, \label{eq:q-decomposition} 
\end{equation} 
where $q_f$ solves the inhomogeneous plant equation \eqref{eq:spatial-resolvent-ode} with zero initial value. With $y=W_C\Gamma(q)$, the transport equations and $z_j(0)=y$ give 
\begin{equation} 
z_j(\rho)=e^{-s\tau_j\rho}y +\tau_j\int_0^\rho e^{-s\tau_j(\rho-\sigma)} g_j(\sigma)\,{\rm d}\sigma. \label{eq:transport-resolvent} 
\end{equation} 
In particular, 
\begin{equation} 
z_j(1)=e^{-s\tau_j}y+d_{j,s},\qquad d_{j,s}=\tau_j\int_0^1e^{-s\tau_j(1-\sigma)} g_j(\sigma)\,{\rm d}\sigma. \label{eq:transport-endpoint} 
\end{equation} 
Substitution into \eqref{eq:frequency-domain-conditions} gives the remaining boundary conditions as a single equation for $c$, 
\begin{equation} \Delta_\tau(s)c =-\begin{bmatrix} (W_{B,1}+K_\tau(s)W_C)\Gamma(q_f)+\sum_{j=1}^r K_jd_{j,s}\\ W_{B,2}\Gamma(q_f) \end{bmatrix}. \label{eq:characteristic-resolvent-equation}
\end{equation}
If $\det\Delta_\tau(s)\ne0$, this equation determines $c$ uniquely. Equations \eqref{eq:q-decomposition} and \eqref{eq:transport-resolvent} then give the unique solution $Z\in D(\A_\tau)$ for each $F\in X_\tau$. Since $\A_\tau$ is closed, the inverse is bounded, so $s\in\rho(\A_\tau)$. 
If $\det\Delta_\tau(s)=0$, choose $0\ne c\in\ker\Delta_\tau(s)$ and set $F=0$ in the same construction.
Then $q=\Phi_sc$ and $z_j(\rho)=e^{-s\tau_j\rho}W_C\Gamma(q)$ satisfy all boundary conditions. Since $q(0)=c\ne0$, the resulting state is a nonzero eigenvector of $\A_\tau$ with eigenvalue $s$. This proves \eqref{eq:characteristic-resolvent-equivalence} and we also see that all zeros of $\det\Delta_\tau$ are eigenvalues of $\mathcal A_\tau$.
\medskip\\
We continue with the proof of \eqref{eq:strip-resolvent-bound}. Fix $b\geq0$ and let $s\in\rho(\A_\tau)$ with $|\Re s|\leq b$. Lemma~\ref{lem:endpoint-aiep} and \eqref{eq:transport-endpoint} give
\[ 
\|q_f\|_{\mathrm L^\infty}\leq C_b\|f\|_{\mathrm L^2}, \qquad \|d_{j,s}\|\leq\tau_je^{b\tau_j}\|g_j\|_{\mathrm L^2}. 
\] 
Since $K_\tau(s)$ is bounded on the considered strip $|\mathrm{Re}s|\leq b$, the norm of the right-hand side of \eqref{eq:characteristic-resolvent-equation} is at most $C_b\|F\|_{X_\tau}$. Hence 
\[ 
\|c\|\leq C_b\|\Delta_\tau(s)^{-1}\|\,\|F\|_{X_\tau}.
\] 
The same lemma bounds $\|q\|_{\mathrm L^\infty}$, and therefore $\|y\|$, by $C_b(\|c\|+\|f\|_{\mathrm L^2})$. From \eqref{eq:transport-resolvent} we also have 
\[ 
\|z_j\|_{\mathrm L^2} \leq e^{b\tau_j}\bigl(\|y\|+\tau_j\|g_j\|_{\mathrm L^2}\bigr). 
\] 
Furthermore, since $x=\Hh^{-1}q$ and the spatial interval has length one, we have
 \[ 
 \|x\|_{\mathrm L^2} \leq \|\Hh^{-1}\|_{\mathrm L^\infty}\|q\|_{\mathrm L^2} \leq \|\Hh^{-1}\|_{\mathrm L^\infty}\|q\|_{\mathrm L^\infty}. 
 \]

Combining these bounds with the equivalence of the weighted and unweighted norms and using Lemma~\ref{lem:endpoint-aiep}, we obtain 
\[ 
\begin{aligned} 
    \|(s-\A_\tau)^{-1}F\|_{X_\tau}=\|Z\|_{X_\tau} &\leq C\biggl(\|x\|_{\mathrm L^2} +\sum_{j=1}^r\|z_j\|_{\mathrm L^2}\biggr)\\ &\leq C_b\biggl(\|q\|_{\mathrm L^\infty} +\sum_{j=1}^r\|g_j\|_{\mathrm L^2}\biggr)\\ &\leq C_b\biggl(\|c\|+\|f\|_{\mathrm L^2} +\sum_{j=1}^r\|g_j\|_{\mathrm L^2}\biggr)\\ &\leq C_b\bigl(\|c\|+\|F\|_{X_\tau}\bigr). 
\end{aligned} 
\] 
The boundary equation \eqref{eq:characteristic-resolvent-equation} gives $\|c\|\leq C_b\|\Delta_\tau(s)^{-1}\|\,\|F\|_{X_\tau}$. Substituting this bound into the last inequality yields 
\[ 
 \|(s-\A_\tau)^{-1}F\|_{X_\tau} \leq C_b\bigl(1+\|\Delta_\tau(s)^{-1}\|\bigr)\|F\|_{X_\tau}. 
\] 
Taking the supremum over all $F\in X_\tau$ with $\|F\|_{X_\tau}=1$ proves \eqref{eq:strip-resolvent-bound}.
\medskip\\
Next, we prove \eqref{eq:strip-characteristic-bound}. Fix some $s_*\in\rho(\A_\tau)$. Given $d\in\C^n$, we construct a solution of the homogeneous differential equations at $s$ whose boundary residual in \eqref{eq:frequency-domain-conditions} is $d$. We define boundary trace data
by setting 
\[ 
b_0=\Delta_\tau(s_*)^{-1}d,\qquad b_1=\Phi_{s_*}(1)b_0,\qquad y_*=W_C\binom{b_1}{b_0},\qquad t_j=e^{-s_*\tau_j}y_*. 
\] 
These data are bounded by a fixed constant times $\|d\|$. By the definition of $\Delta_\tau(s_*)$ they satisfy 
\begin{equation}
\begin{bmatrix} 
(W_{B,1}+K_0W_C)\binom{b_1}{b_0}+\sum_{j=1}^rK_jt_j\\ W_{B,2}\binom{b_1}{b_0} 
\end{bmatrix} 
=\Delta_\tau(s_*)b_0=d.
\label{eq:reference-boundary-lifting} 
\end{equation} 
At the parameter $s$, interpolate between homogeneous solutions propagated from the two boundary points. Define $Z_d=(\Hh^{-1}q_d,z_{1,d},\ldots,z_{r,d})\in D(\A_{\max,\tau})$ by
\begin{align*} 
q_d(\zeta)&=(1-\zeta)\Phi_s(\zeta)b_0 +\zeta\Phi_s(\zeta)\Phi_s(1)^{-1}b_1,\\ z_{j,d}(\rho)&=(1-\rho)e^{-s\tau_j\rho}y_* +\rho e^{s\tau_j(1-\rho)}t_j. 
\end{align*} 
These functions satisfy the prescribed boundary data, so $Z_d$ has boundary residual $d$ and $z_{j,d}(0)=W_C\Gamma(q_d)$. Put $G_d=(s-\A_{\max,\tau})Z_d$. In computing $G_d$, only the derivatives of the scalar interpolation weights contribute. Its components are 
\begin{align*} 
(G_d)_x&=P_1\Phi_s(\cdot)b_0-P_1\Phi_s(\cdot)\Phi_s(1)^{-1}b_1,\\ (G_d)_j&=\tau_j^{-1}\bigl(-e^{-s\tau_j\cdot}y_* +e^{s\tau_j(1-\cdot)}t_j\bigr). 
\end{align*}
Since the reference point $s_*$ is fixed, the endpoint values
$b_0,b_1,y_*$ and $t_j$ are obtained from $d$ by fixed linear maps.
Hence there is a constant $C_*>0$ such that
\begin{align}
    \label{eq:all_with_d}
  \|b_0\|+\|b_1\|+\|y_*\|+\sum_{j=1}^r\|t_j\|
  \leq C_*\|d\|.
\end{align}
Let $M_b$ denote the bound in \eqref{eq:strip-fundamental-bound}.
Taking the initial point first at $0$ and then at $1$, and recalling
that $\Phi_s(0)=I_n$, gives
\[
  \|\Phi_s(\zeta)\|\leq M_b,\qquad
  \|\Phi_s(\zeta)\Phi_s(1)^{-1}\|\leq M_b
  \qquad \text{for all $|\Re s|\leq b$, $0\leq\zeta\leq1$.}
\]
Since the interpolation weights lie in $[0,1]$, the formulas for
$q_d$ and $(G_d)_x$ therefore yield
\[
  \|q_d\|_{\mathrm L^\infty}+\|(G_d)_x\|_{\mathrm L^\infty}
  \leq (1+\|P_1\|)M_b\bigl(\|b_0\|+\|b_1\|\bigr).
\]
Similarly, both $|e^{-s\tau_j\rho}|$ and $|e^{s\tau_j(1-\rho)}|$
are bounded by $e^{b\tau_j}$ for $0\leq\rho\leq1$. Thus
\[
  \|z_{j,d}\|_{\mathrm L^\infty}+\|(G_d)_j\|_{\mathrm L^\infty}
  \leq (1+\tau_j^{-1})e^{b\tau_j}
       \bigl(\|y_*\|+\|t_j\|\bigr).
\]
Finally, $x_d=\Hh^{-1}q_d$ with $\Hh^{-1}$ bounded, and on $[0,1]$
each $\mathrm L^2$-norm is bounded by the corresponding
$\mathrm L^\infty$-norm. Summing the component estimates and using norm equivalence of weighted and unweighted norms and
\eqref{eq:all_with_d} yields
\begin{equation}
  \|Z_d\|_{X_\tau}+\|G_d\|_{X_\tau}\leq C_b\|d\|,
  \qquad |\Re s|\leq b.
  \label{eq:uniform-boundary-lifting}
\end{equation}
Now set $U=Z_d-(s-\A_\tau)^{-1}G_d$. Then $(s-\A_{\max,\tau})U=0$. Since the subtracted state belongs to $D(\A_\tau)$, $U$ still has boundary residual $d$ and satisfies the 
transport boundary conditions at $\rho=0$. Consequently its plant component satisfies $\Hh x_U=\Phi_sc$ with $\Delta_\tau(s)c=d$. By \eqref{eq:strip-fundamental-bound}, propagation from $\zeta$ back to $0$ gives $\|c\|\leq C_b\|\Phi_s(\zeta)c\|$ for every $\zeta$. Squaring and integrating over $[0,1]$ therefore gives with \eqref{eq:uniform-boundary-lifting}
\[
\|\Delta_\tau(s)^{-1}d\|=\|c\| \leq C_b\|\Hh x_U\|_{\mathrm L^2} \leq C_b\|U\|_{X_\tau}\leq C_b\bigl(1+\|(s-\A_\tau)^{-1}\|\bigr)\|d\|.
\] 
Taking the supremum over $\|d\|=1$ proves \eqref{eq:strip-characteristic-bound}. 
\end{proof}

In the following, we prove a lemma on entire matrix-valued functions which transfers a uniform lower bound from the imaginary axis to each strip $0\leq\Re s\leq b$, provided there are no zeros in the open right half-plane.

\begin{lemma}\label{lem:montel-strip} 
Let $D:\C\to\C^{n\times n}$ be entire and assume that 
\begin{equation}
\sup_{|\Re s|\leq b}\|D(s)\|<\infty \qquad\text{for all }b>0. 
\label{eq:analytic-strip-boundedness} 
\end{equation}
Suppose also that 
$\det D(s)\ne0$ for all $\Re s>0$, and $\inf_{\beta\in\R}\sigma_{\min}(D(i\beta))>0$.
Then, for every $b>0$, 
\begin{equation}
\inf_{0\leq\Re s\leq b}\sigma_{\min}(D(s))>0.
\label{eq:analytic-strip-margin} 
\end{equation} 
\end{lemma} 
\begin{proof} 
Let $\displaystyle\inf_{\beta\in\R}\sigma_{\min}(D(i\beta))>0$ and suppose that \eqref{eq:analytic-strip-margin} fails for some $b>0$. Choose $s_\nu=a_\nu+i\beta_\nu$, with $a_\nu\in[0,b]$, such that $\sigma_{\min}(D(s_\nu))\to0$. 
Passing to a subsequence, assume $a_\nu\to a\in[0,b]$ and define 
\[ 
D_\nu(z)=D(z+i\beta_\nu),\qquad z\in\C. 
\] 
For each compact $K\subset\C$, choose $b_K>0$ with $|\Re z|\leq b_K$ on $K$. Vertical translations do not change the real part, so 
\[
\sup_\nu\sup_{z\in K}\|D_\nu(z)\| \leq\sup_{|\Re s|\leq b_K}\|D(s)\|<\infty.
\]
By Montel's theorem \cite[Theorem VII.2.9]{Conway1978}, applied entrywise, there exists a subsequence converging locally uniformly on $\C$ to an entire matrix-valued function $D_\infty$.
Recall that the smallest singular value is Lipschitz continuous, since its variational characterization
\[ 
\sigma_{\min}(A)=\min_{\|v\|=1}\|Av\|
\] 
and the triangle inequality imply 
\[
|\sigma_{\min}(A)-\sigma_{\min}(B)| \leq \|A-B\|, \qquad A,B\in\C^{n\times n}. 
\]
This continuity gives 
\[ 
\sigma_{\min}(D_\infty(0)) =\lim_{\nu\to\infty}\sigma_{\min}(D(i\beta_\nu))\geq\inf_{\beta\in\R}\sigma_{\min}(D(i\beta))>0. 
\]
In particular, $D_\infty(0)$ is invertible. Moreover, 
\[ 
\|D_\nu(a_\nu)-D_\infty(a)\| \leq{}\sup_{t\in[0,b]}\|D_\nu(t)-D_\infty(t)\|+\|D_\infty(a_\nu)-D_\infty(a)\|\longrightarrow0. 
\] 
Thus $\sigma_{\min}(D_\infty(a))=0$. 
The case $a=0$ contradicts the invertibility of $D_\infty(0)$. If $a>0$, consider the locally uniformly convergent sequence $d_\nu=\det D_\nu\to\det D_\infty=d_\infty$. 
Since each $d_\nu$ is nonvanishing in the open right
half-plane, Hurwitz's theorem
\cite[Corollary~VII.2.6]{Conway1978} implies that
$d_\infty$ is either nonvanishing or identically zero
in the open right half-plane. Since $\det D_\infty(a)=0$, the second alternative holds. Since $d_\infty$ is entire, the identity theorem
\cite[Theorem~IV.3.7]{Conway1978} implies that
$d_\infty\equiv0$ on $\C$, contradicting
$d_\infty(0)\neq0$.
\end{proof}
In the following, we present the main result on delay-dependent stability. 
\begin{theorem}\label{thm:frequency-test} 
Suppose that Assumption \ref{ass:plant} holds and that the operator $\A_{\tau}$ given by \eqref{eq:augmented-generator} generates a $C_0$-semigroup $(T_\tau(t))_{t\geq 0}$ on $X_{\tau}$. Then this semigroup is exponentially stable if and only if 
\begin{equation} \det\Delta_{\tau}(s)\ne0\qquad \text{for all $\Re s>0$} 
\label{eq:no-unstable-characteristic-roots} 
\end{equation} 
and
\begin{equation} \inf_{\beta\in\R} \sigma_{\min}(\Delta_{\tau}(i\beta))>0. 
\label{eq:frequency-margin} 
\end{equation} 
\end{theorem} 
\begin{proof} 
First, we prove that \eqref{eq:no-unstable-characteristic-roots} and \eqref{eq:frequency-margin} imply exponential stability. By Lemma~\ref{lem:endpoint-aiep}, the matrix $\Phi_s(1)$ is entire and bounded on every finite vertical strip. The same properties hold for $K_{\tau}(s)$ and hence for $\Delta_{\tau}(s)$. Lemma~\ref{lem:montel-strip} applied to \eqref{eq:no-unstable-characteristic-roots} and \eqref{eq:frequency-margin} therefore gives a uniform lower singular-value bound on $0\leq\Re s\leq b$ for every $b>0$. Proposition~\ref{prop:characteristic-resolvent} yields 
\begin{equation} 
\{s:0\leq\Re s\leq b\}\subset\rho(\A_{\tau}),\qquad \sup_{0\leq\Re s\leq b}\|(s-\A_{\tau})^{-1}\|<\infty. 
\label{eq:uniform-strip-operator-resolvent} 
\end{equation}
It remains to bound the resolvent for $\Re s>b$. Since $\A_{\tau}$ is a semigroup generator, there exist $M_0\geq1$ and $\gamma_0\in\R$ such that $\|T_{\tau}(t)\|\leq M_0e^{\gamma_0t}$. For $\Re s>\gamma_0$, the Laplace representation gives 
\begin{equation}
    \label{eq:laplace}
(s-\A_{\tau})^{-1}Z =\int_0^\infty e^{-st}T_{\tau}(t)Z\,dt, \qquad \|(s-\A_{\tau})^{-1}\| \leq\frac{M_0}{\Re s-\gamma_0}. 
\end{equation}  
Choose $b>\max\{0,\gamma_0\}$. The Laplace estimate is uniform for $\Re s\geq b$, and \eqref{eq:uniform-strip-operator-resolvent} handles the remaining strip. Consequently,
\begin{equation}
\label{resolvent_properties}    
\{s:\Re s\geq0\}\subset\rho(\A_{\tau}),\qquad \sup_{\Re s\geq0}\|(s-\A_{\tau})^{-1}\|<\infty.
\end{equation}
The Gearhart--Huang--Pr\"uss theorem for $C_0$-semigroups now proves exponential stability, see  \cite{DellOroSeifert2023}. \\
Conversely, assume that the semigroup $(T_{\tau}(t))_{t\geq 0}$ is exponentially stable, i.e., $\|T_{\tau}(t)\|\leq M e^{-\omega t}$ for some $M\geq1$ and $\omega>0$, then the Laplace representation \eqref{eq:laplace} implies \eqref{resolvent_properties}. 
The equivalence \eqref{eq:characteristic-resolvent-equivalence} gives \eqref{eq:no-unstable-characteristic-roots}, and the reverse estimate \eqref{eq:strip-characteristic-bound} on $i\R$ gives $\sup_{\beta\in\R}\|\Delta_{\tau}(i\beta)^{-1}\|<\infty$. Since $\sigma_{\min}(D)=\|D^{-1}\|^{-1}$ for an invertible square matrix $D$, this is precisely \eqref{eq:frequency-margin}. 
\end{proof} 

\begin{remark}
For $\eta\geq0$, a repetition of the arguments in the proof of Theorem~\ref{thm:frequency-test} with the spectral parameter shifted by $-\eta$ shows that $e^{\eta t}T_{\tau}(t)$ is exponentially stable if and only if 
\[ 
\det\Delta_{\tau}(s)\ne0\quad \text{for all $\Re s>-\eta$},\qquad 
\inf_{\beta\in\R}\sigma_{\min} (\Delta_{\tau}(-\eta+i\beta))>0. 
\] 
These conditions characterize the decay at some rate strictly larger than $\eta$. Indeed, 
$(s-(\A_{\tau}+\eta I))^{-1} =(s-\eta-\A_{\tau})^{-1}$, and the estimates from Lemma~\ref{lem:montel-strip} can be applied to $D(s)=\Delta_{\tau}(s-\eta)$. 
\end{remark}

We now combine the semigroup generation conditions in Proposition~\ref{prop:generation} with the frequency criterion. 
\begin{corollary}
\label{cor:delay-dependent-general-gains} 
Consider the first-order boundary control system \eqref{eqn:pHS} with delayed boundary feedback \eqref{eq:delayed-feedback}. Suppose that Assumption~\ref{ass:plant} and the diagonalizability condition
\eqref{eq:jmz-diagonalisation} hold. 
\medskip\\
Assume further that at least one of the following conditions is satisfied:
\begin{enumerate}[label=\textup{(\roman*)},leftmargin=2.2em] 
    \item $\mathsf W_1\Hh(1)Z^+(1) \oplus\mathsf W_0\Hh(0)Z^-(0)=\C^n,$ where $Z^\pm(\zeta)$ are the positive and negative spectral subspaces of $P_1\Hh(\zeta)$, respectively;
    \item the plant \eqref{eqn:pHS} is port-Hamiltonian in the sense of \eqref{eq:plant-passivity} with $\He(K_0)\geq0$.
\end{enumerate}
Then $\mathcal{A}_\tau$ generates a $C_0$-semigroup on $X_\tau$, which is exponentially stable if and only if the following conditions hold:
\begin{enumerate}[label=\textup{(\roman*)},
leftmargin=2.2em,resume]
\item $\det\Delta_{\tau}(s)\ne0$ whenever $\Re s>0$; 
\item $\displaystyle\inf_{\beta\in\R}\sigma_{\min} (\Delta_{\tau}(i\beta))>0$. 
\end{enumerate}
\end{corollary} 
\begin{proof}
The generation property follows from Proposition \ref{prop:generation} (i) or (ii). The characterization of exponential stability then follows directly from Theorem \ref{thm:frequency-test}.
\end{proof}

\section{Examples}
This section is devoted to two examples based on the wave equation, which illustrate the application of the delay-independent and delay-dependent stability criteria established above.

\subsection{Delay-independent stability of the wave equation}
We consider the wave equation
\begin{equation*}
    \rho(\zeta) \frac{\partial^2 \omega}{\partial t^2}(\zeta,t) = \frac{\partial}{\partial\zeta} \left( T(\zeta) \frac{\partial \omega}{\partial \zeta} (\zeta,t) \right), \qquad \zeta \in (0,1), \qquad t>0, 
\end{equation*}
with the initial conditions
\begin{equation*}
    \omega(\zeta,0) = \omega^{0}(\zeta), \qquad \frac{\partial\omega}{\partial t}(\zeta,0) = \omega^{1}(\zeta), \qquad \zeta \in (0,1) .
\end{equation*}
Here $\omega(\zeta,t)$ is the vertical displacement of the wave at position $\zeta$ and time $t$, $T$ is the Young’s modulus of the string, and $\rho$ is the mass density. We assume that
$T,\rho\in W^{1,\infty}((0,1);\mathbb{R})$ are uniformly positive. We define
\begin{equation*}
x(\zeta,t)=
\begin{pmatrix}
\rho(\zeta)\frac{\partial\omega}{\partial t}(\zeta,t)\\
\frac{\partial\omega}{\partial \zeta}(\zeta,t)
\end{pmatrix},\quad \Hh(\zeta)= \begin{bmatrix}
        \frac{1}{\rho(\zeta)} & 0 \\ 
        0 & T(\zeta)
    \end{bmatrix}, \quad P_{1} = \begin{bmatrix}
        0 & 1 \\ 
        1 & 0 
    \end{bmatrix}, \quad \text{and} \quad  P_{0}=0.
\end{equation*}
Thus, the wave equation can be written in the form of a first-order port-Hamiltonian system. We consider the following boundary conditions
\begin{align*}
    \frac{\partial \omega}{\partial t}(0,t) =0, \qquad
   u(t)=T(1) \frac{\partial \omega}{\partial\zeta}(1,t) , \qquad y(t)=\frac{\partial \omega}{\partial t}(1,t).
\end{align*}
In this case, we have
$$
(\Hh x)(1)=
\begin{pmatrix}
\CC x\\
\BB x
\end{pmatrix},
$$
and consequently,
$$
\Vert (\Hh x)(1)\Vert^2
=\Vert \BB x \Vert^2+\Vert \CC x\Vert^2.
$$
Therefore, Assumption \ref{ass:boundary-detectability} is satisfied with
$$ a=1 \quad \text{and } c_{\rm d}=1.$$
We consider the delayed boundary feedback
$$
u(t)=-\mu_0 y(t)-\mu_1\widetilde y(t-\tau),
$$
where $\mu_0,\mu_1>0$.
From Corollary \ref{cor:scalar-weights}, for $ \mu_0 > \mu_{1}$, the closed-loop operator generates an exponentially stable contraction semigroup for every positive delay vector.

\subsubsection{Comparison of theoretical decay estimates}
We compare our decay estimates with those of Nicaise, Valein, and Fridman \cite{nicaise2009stability}, whose framework for the wave equation with time-varying boundary 
delay includes the constant-delay case.
\medskip\\
For $\rho(\zeta)=T(\zeta)=1$, $\mu_0=1.2$, $\mu_1=0.35$, 
and $\tau=0.5$, the two models coincide after an appropriate rescaling. By Theorem 3.4 and Remark 5 in \cite{nicaise2009stability}, the decay exponent in our original time variable is
\[
\omega_{\mathrm{NVF}}
=\frac{2\gamma}{e(1+2\pi\gamma)},
\]
where $\gamma>0$ satisfies
\[
\gamma<\frac{1}{2\pi},\quad
\gamma\leq
\frac{-\lambda_{\max}(\Psi_q)}
{q+\pi(1+2\mu_0^2)},
\]
with $\Psi_q$ denoting the associated dissipation matrix.
Optimizing $\gamma$ with respect to $q$ yields
$q\approx1.1777174$ and $\gamma\approx0.03176798$.
Consequently,
\[
\omega_{\mathrm{NVF}}\approx0.0194844,\quad
M_{\mathrm{NVF}}
=\sqrt{\frac{1+2\pi\gamma}{1-2\pi\gamma}}
\approx1.22424.
\]
Let $L(\zeta)=\zeta$, $E(\zeta)=\frac{e^\zeta-1}{e-1}$, and $P(\zeta)=\frac{\zeta+\zeta^2}{2}$ denote the linear, exponential, and quadratic multipliers, respectively.
\begin{table}[htbp]
\centering
\caption{Decay estimates for different multipliers with
$\mu_0=1.2$, $\mu_1=0.35$, and $\tau=0.5$.}
\label{tab:multiplier_comparison}
\renewcommand{\arraystretch}{1.1}
\small
\begin{tabular}{ccccc}
\hline
$m(\zeta)$ & $m_1(\zeta)$ & $Q$ & $M$ & $\omega$ \\
\hline
$L(\zeta)$ & $L(1-\zeta)$ & 1.16658 & 1.20980 & \textbf{0.07919} \\
$L(\zeta)$ & $E(1-\zeta)$ & 1.14712 & 1.18991 & 0.07343 \\
$L(\zeta)$ & $P(1-\zeta)$ & 1.14024 & \textbf{1.18316} & 0.07141 \\
$E(\zeta)$ & $L(1-\zeta)$ & 1.17948 & 1.22362 & 0.04832 \\
$E(\zeta)$ & $E(1-\zeta)$ & 1.16658 & 1.20980 & 0.04609 \\
$E(\zeta)$ & $P(1-\zeta)$ & 1.16187 & 1.20487 & 0.04527 \\
$P(\zeta)$ & $L(1-\zeta)$ & 1.18217 & 1.22656 & 0.04191 \\
$P(\zeta)$ & $E(1-\zeta)$ & 1.17078 & 1.21424 & 0.04022 \\
$P(\zeta)$ & $P(1-\zeta)$ & 1.16658 & 1.20980 & 0.03960 \\
\hline
\end{tabular}
\end{table}
\newpage
\begin{figure}[htbp]
    \centering
    \includegraphics[width=0.7\textwidth]{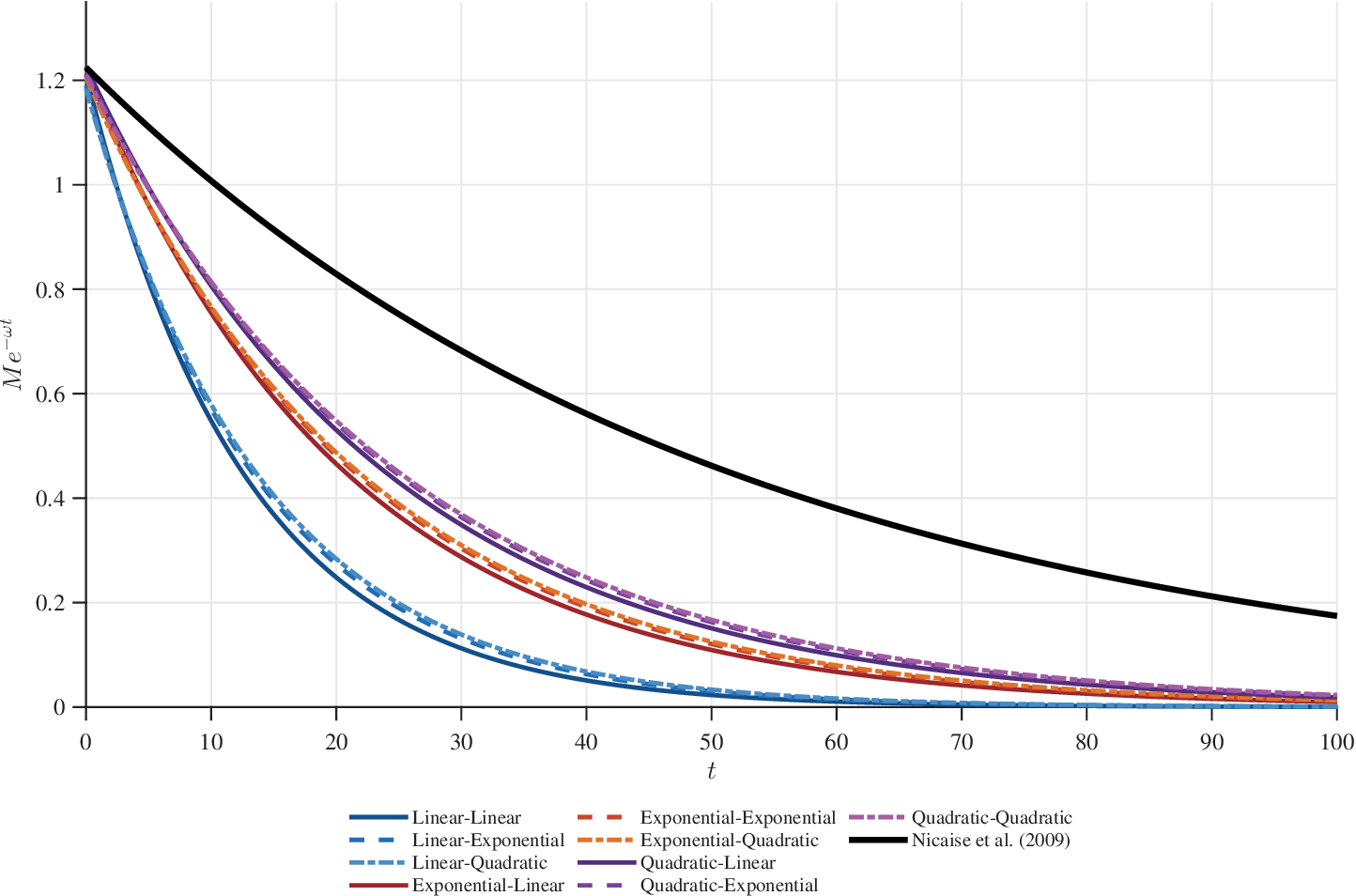}
    \caption{Comparison of the theoretical exponential decay
    bounds $M e^{-\omega t}$ obtained using different
    combinations of multiplier functions and the estimate
    of Nicaise et al.\cite{nicaise2009stability}.}
    \label{fig:decay_comparison}
\end{figure}
For each pair $(m,m_1)$ in Table \ref{tab:multiplier_comparison},
we optimize the decay estimate of Theorem \ref{thm:explicit-decay}.
For the considered parameters, $M_Q>0$ if and only if
$0.052176<Q<2.347824$, with
\[
\varepsilon_Q
=\frac{1.2-\sqrt{(Q-1.2)^2+0.35^2}}{2}.
\]
Setting
\[
c_m=\min_{\zeta\in[0,1]}m'(\zeta),\quad
d_m=-\max_{\zeta\in[0,1]}m_1'(\zeta),
\]
we balance the terms in $c_{1,\varepsilon}$ and ensure
$c_{2,\varepsilon}<\varepsilon_Q$ by choosing
\[
\varepsilon_1=\frac{c_m}{2d_m}\varepsilon_0,\quad
\varepsilon_0=0.99\frac{\varepsilon_Q}
{1.94+\frac{Qc_m}{4d_m}}.
\]
We then maximize $\varepsilon_0$ over the admissible
interval of $Q$. Since
$\Vert m\Vert_\infty=\Vert m_1\Vert_\infty=1$
and $\varepsilon_1\leq\varepsilon_0$, we obtain
\[
M=\sqrt{\frac{1+\varepsilon_0}{1-\varepsilon_0}},
\quad
\omega=\frac{\varepsilon_0c_m}{2(1+\varepsilon_0)}.
\]
\subsection{Delay-dependent stability of the wave equation}
\label{sec:wave-delay-case-study} 
\begin{figure}[!htb] 
\centering 
\includegraphics[width=0.86\linewidth]{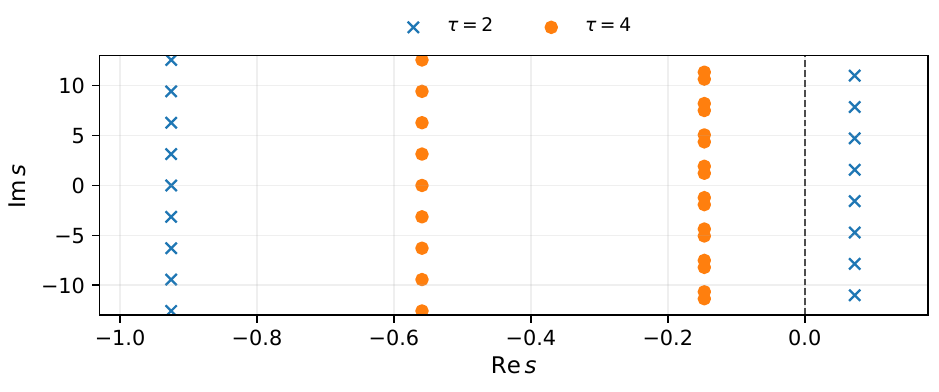} 
\caption{Eigenvalues of the augmented generator $\mathcal{A}_\tau$ for the two delays in the displayed frequency range.} 
\label{fig:wave-case-spectrum} 
\end{figure}

We illustrate the delay-dependent stability criterion for a homogeneous string with fixed feedback gains and two different delays. 
Consider 
\begin{equation}\label{eq:wave-case-model}
\begin{aligned}
w_{tt}(\zeta,t)&=w_{\zeta\zeta}(\zeta,t),\quad 0<\zeta<1,\quad t>0,\\ w(0,t)&=0,\\ w_\zeta(1,t)&=-\mu_0 w_t(1,t)-\mu_1\widetilde y(t-\tau), \qquad y(t)=w_t(1,t), 
\end{aligned} 
\end{equation} 
where $\widetilde y$ includes the prescribed output history. We choose $\mu_0=0.1$ and $\mu_1=0.2$. Since $\mu_0<\mu_1$, the dissipation LMI $\mathcal M_Q\geq0$ is infeasible for every $Q>0$. Nevertheless, the system generates a $C_0$-semigroup for every $\tau>0$. Indeed, for $x=(w_t,w_\zeta)^\top$, $\Hh=I_2$ and $P_1=\left[\begin{smallmatrix}0&1\\1&0\end{smallmatrix}\right]$, 
the positive and negative spectral subspaces are spanned by $(1,1)^\top$ and $(1,-1)^\top$,
respectively.
The instantaneous boundary conditions $\mu_0x_1(1)+x_2(1)=0$ and $x_1(0)=0$ give 
\[ 
\mathsf W_1 Z^+(1)=\operatorname{span}\left\{\binom{1+\mu_0}{0}\right\}, \qquad \mathsf W_0 Z^-(0)=\operatorname{span}\left\{\binom{0}{1}\right\}. 
\] 
Their direct sum is $\C^2$, so Proposition~\ref{prop:generation}(i) applies. With $K_\tau(s)=\mu_0+\mu_1e^{-s\tau}$, the characteristic matrix and its negative determinant are
\begin{equation}\label{eq:wave-case-characteristic} 
\Delta_\tau(s)=\begin{bmatrix} \sinh s+K_\tau(s)\cosh s&\cosh s+K_\tau(s)\sinh s\\1&0 \end{bmatrix},\qquad D_\tau(s)=-\det\Delta_\tau(s). 
\end{equation} 
For $\tau=2\ell$, $\ell\in\N$, we obtain $D_{2\ell}(s)= \frac{e^{-(2\ell+1)s}p_\ell(e^{2s})}{20}$, where
\[ 
p_\ell(r)=11r^{\ell+1}+9r^\ell+2r-2.
\] 
Figure~\ref{fig:wave-case-spectrum} shows the eigenvalues $s=\frac{\log|r|+i(\arg r+2\pi k)}{2}$, $k\in\mathbb Z$, associated with the polynomial roots $r$. The spectral abscissae for $\tau=2$ and $\tau=4$ are approximately $0.0730$ and $-0.1467$, respectively. 

\begin{figure}[!htb] 
\centering 
\includegraphics[width=0.86\linewidth]{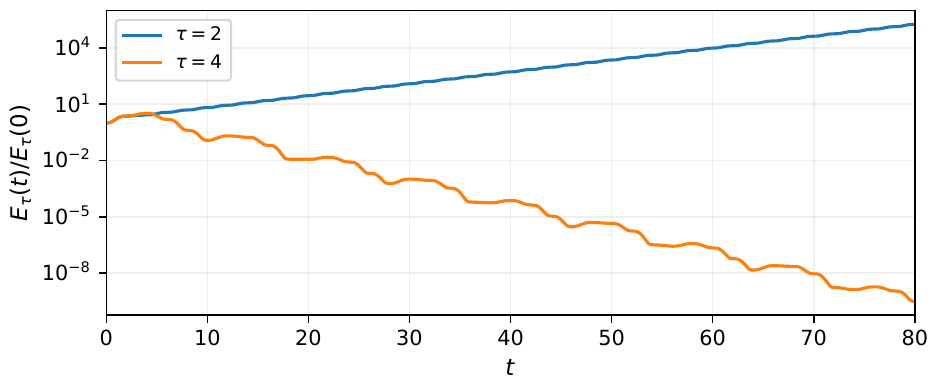} \caption{Augmented energy for the same initial wave and zero output history. The curves are evaluations of the continuous characteristic solution for $\tau=2$ and $\tau=4$.} 
\label{fig:wave-case-energy}
\end{figure}

For $\tau=2$, $p_1(-1)=-2$ and $p_1(r)\to\infty$ as $r\to-\infty$, so there is a root $r<-1$. The other root lies in $(0,1)$ since $p_1(0)=-2$ and $p_1(1)=20$. Hence the semigroup is unstable. For $\tau=4$, we verify that all roots lie in the open unit disk using the Schur recursion, which we briefly describe next. For a real polynomial $p$ of degree $d\geq1$ with leading coefficient $a>0$ and constant coefficient $c$, the condition $|c|<a$ permits the reduction 
\[ q(r)=\frac{ap(r)-cr^dp(\frac1r)}{r}.
\] 
The polynomial $q$ has degree $d-1$. Under $|c|<a$, $p$ has all its roots in the open unit disk if and only if $q$ does, by Rouch\'e's theorem applied to $ap$ and $rq$ (on $|r|=1$, $|r^dp(\frac{1}{r})|=|p(r)|$ and $p,q$ have the same boundary zeros). 
The test is repeated until a nonzero constant is reached. For $p_2$, the successive polynomials, up to positive scaling, are 
\[ 
11r^3+9r^2+2r-2,\qquad 117r^2+103r+40,\qquad 157r+103.
\] 
Since $2<11$, $40<117$ and $103<157$, the test establishes strict unit-disk stability. Hence $D_4$ has no zeros in the closed right half-plane. For both delays, the singular values of $\Delta_\tau(i\beta)$ are $\pi$-periodic and neither polynomial has a unit-circle zero. Thus $\displaystyle \inf_{\beta\in\R}\sigma_{\min}(\Delta_\tau(i\beta))>0$ for both delays. By Theorem~\ref{thm:frequency-test}, the semigroup for $\tau=4$ is exponentially stable. The unstable case $\tau=2$ illustrates why the imaginary-axis condition alone is insufficient. For the time-domain comparison, we use the same compatible initial data $w(\zeta,0)=\frac4\pi\sin(\pi\zeta/2)$, $w_t(\zeta,0)=0$ and $g\equiv0$ on $[-\tau,0]$. Figure~\ref{fig:wave-case-energy} shows the augmented energy for $Q=1$, \[ E_\tau(t)=\frac12\int_0^1 (|w_t|^2+|w_\zeta|^2)\,d\zeta +\frac12\int_{t-\tau}^{t}|\widetilde y(s)|^2\,ds. \] The curves are obtained from the exact travelling-wave representation $w(\zeta,t)=f(t+\zeta)-f(t-\zeta)$: for $h(t)=f'(t+1)$, the boundary condition in \eqref{eq:wave-case-model} becomes \[ 11h(t)+9h(t-2)+2h(t-\tau)-2h(t-\tau-2)=0. \] The initial characteristic profile is $h(t)=\sin(\frac{\pi(t+2)}{2})$ on $[-2,0]$, extended periodically to $[-\tau-2,0]$ by the zero output history. The recurrence determines the energy curves without a spatial approximation. Both initial energies equal one. For $\tau=4$, the energy exhibits transient growth followed by an oscillatory decay to zero, whereas for $\tau=2$ it grows. 

In the notation of \cite{XuYungLi:2006}, our feedback gains correspond to $k=0.3$ and $\mu=\frac13$. This gives a counterexample to the assertion in \cite[Theorem~4.1(3)]{XuYungLi:2006} that instability holds for every positive delay when $\mu < \frac12$.
The final approximation step in its proof (p.~783) requires a Rouch\'e comparison on contours moving to higher frequencies, which does not follow from convergence of the delays alone. In fact, for $\tau_n=4-\frac{2}{(2n+1)}$ and $\beta_n=(n+\frac12)\pi$, $n\geq1$, we have $(4-\tau_n)\beta_n=\pi$. 
The equation $\tanh\eta_n+0.1-0.2e^{-\tau_n\eta_n}=0$ has a positive solution $\eta_n$, and substitution into \eqref{eq:wave-case-characteristic} gives $D_{\tau_n}(\eta_n+i\beta_n)=0$. Thus unstable delays approach the stable value $4$, with the frequencies of the unstable eigenvalues tending to infinity. Exponential stability at $\tau=4$ is therefore not robust with respect to small perturbations of the delay.

\section{Conclusion}
The present work contributes to the stability analysis of first-order boundary control systems under feedback involving multiple constant delays. By introducing auxiliary transport equations, we reformulated the delayed closed-loop system into an augmented first-order system, allowing us to establish semigroup generation and analyze its stability. Both delay-independent and delay-dependent stability criteria are established. In particular, for port-Hamiltonian systems, we employ the multiplier method to derive delay-independent sufficient conditions for exponential stability, together with an explicit estimate of the decay rate. We also obtain a frequency-domain criterion for fixed delays. Finally, examples based on the wave equation illustrate the applicability of the theoretical results.

\section*{Acknowledgments}
This work was funded by the Deutsche Forschungsgemeinschaft (DFG, German Research Foundation) Project-ID 531152215 -- CRC 1701 and the European Union (Horizon Europe MSCA project ModConFlex, grant number 101073558). Ikram El Haskouki gratefully acknowledges the hospitality and support of CRC 1701 at the University of Wuppertal during her research stay.

\section*{AI disclosure}
ChatGPT Astra 6.2 was used for proof reading the document and for working out the delay-dependent stability example in Section 5.2 and for creating the Python code that is used to produce Figures 2 and 3. All AI generated content was checked by the authors and we take full responsibility.

\printbibliography

\end{document}